\RequirePackage{fix-cm}
\documentclass[twoside,11pt]{article}

\usepackage{empheq}
\usepackage{geometry}
\usepackage{enumitem}
\usepackage{amsfonts}
\usepackage{fancyhdr}
\usepackage{amsmath,amssymb,graphicx,amsthm}
\usepackage{adjustbox}

\allowdisplaybreaks
\usepackage{color}

\usepackage{latexsym,indentfirst,amsxtra,bm}

\usepackage{enumerate}

\usepackage{authblk}
\usepackage[numbers,sort&compress]{natbib}         

\numberwithin{equation}{section}

\numberwithin{equation}{section}
\newtheorem{theorem}{Theorem}[section]
\newtheorem{proposition}[theorem]{Proposition}

\newtheorem{lemma}{Lemma}[section]

\theoremstyle{remark}
\newtheorem{remark}{Remark}[section]

\usepackage[titletoc,title]{appendix}
\usepackage{titlesec}
\titlespacing{\section}{0pt}{4ex plus 1ex minus .2ex}{2ex plus .2ex}
\titlespacing{\subsection}{0pt}{2.8ex plus 1ex minus .2ex}{1.2ex plus .2ex}
\titlespacing{\subsubsection}{0pt}{2ex plus .5ex minus .2ex}{0.8ex plus .2ex}
\titleformat{\section}{\Large\bfseries\centering}{\thesection.}{0.6em}{}
\titleformat{\subsection}{\large\bfseries}{\thesubsection.}{0.5em}{}
\titleformat{\subsubsection}[runin]{\normalsize\bfseries}{\thesubsubsection.}{0.4em}{}[.\mbox{\ }]

\numberwithin{equation}{section}

\usepackage{color}
\definecolor{DarkRed}{RGB}{139,0,0}
\definecolor{Purple}{RGB}{128,0,128}
\usepackage{ulem}
\usepackage[hidelinks]{hyperref}

\begin{document}
	
	\title{\Large \bf  
		Global strong solution to one-dimensional full compressible Navier--Stokes equations with temperature-dependent transport coefficients%
		}
	\author{\large
		{\sc Hao Chen}\thanks{School of Mathematics and Statistics, Wuhan University, Wuhan 430072, China. e-mail: hao.chen@whu.edu.cn}
	}

	\date{\today}

	\maketitle
	
	\vspace{-2mm}
	
	{\footnotesize
		\noindent{\bf Abstract}:\quad   
		We study the Cauchy problem for the one-dimensional full compressible Navier--Stokes equations of an ideal polytropic gas with temperature-dependent viscosity $\mu(\theta) = \mu_0 \theta^\alpha$ and heat conductivity $\kappa(\theta) = \kappa_0 \theta^\beta$, subject to the constant far-field state $(1, 0, \Theta)$. Under the condition $\alpha \ge \frac{1}{2}$, $\beta \ge 0$, and $\alpha + \beta > 1$, we prove the global existence, uniqueness, and large-time asymptotic behavior of strong solutions for arbitrarily large initial data whenever the far-field temperature $\Theta$ is sufficiently large. Moreover, the specific volume admits positive lower and upper bounds uniform in time. Our result covers the Chapman--Enskog constitutive laws ($\gamma = \frac{5}{3}$, $\alpha = \beta = \frac{a + 4}{2a} > \frac{1}{2}$) for dilute monatomic gases with repulsive inverse-power potentials $r^{-a}$ ($1 < a < \infty$).

		\vspace{2mm}

		\noindent{\bf Keywords}:\quad
		Full compressible Navier--Stokes equations; Temperature-dependent transport coefficients; Large initial data; Global strong solutions; Large-time behavior.
		
		\vspace{2mm}
		\noindent{\bf Mathematics Subject Classification (2020)}:\quad
		35Q35, 
		76N10. 

		\vspace{2mm}
	}


	\section{Introduction}\label{sec:intro}
	
	The one-dimensional motion of a viscous, heat-conducting, compressible gas is governed in Lagrangian coordinates by the Navier--Stokes system (cf. \cite{Batchelor1967}):
	\begin{align}
		v_t &= u_x, \label{eq:v}\\
		u_t + P_x &= \left(\mu \frac{u_x}{v}\right)_x, \label{eq:u}\\
		\left(e + \frac{u^2}{2}\right)_t + (Pu)_x &= \left(\kappa \frac{\theta_x}{v} + \mu \frac{u u_x}{v}\right)_x, \label{eq:e}
	\end{align}
	where $t > 0$ denotes time, $x \in \mathbb{R}$ is the Lagrangian mass coordinate, and the primary dependent variables are the specific volume $v > 0$, the velocity $u$, and the absolute temperature $\theta > 0$, while $P$, $e$, $\mu$, and $\kappa$ denote the pressure, specific internal energy, viscosity, and heat conductivity, respectively. The thermodynamic variables are related by the Gibbs equation
	\begin{equation}
		\mathrm{d}e = \theta\,\mathrm{d}S - P\,\mathrm{d}v, \label{eq:gibbs}
	\end{equation}
	where $S$ is the specific entropy. We consider an ideal polytropic gas, so that $P$ and $e$ are given by
	\begin{equation}
		P = \frac{R\theta}{v}, \qquad e = c_v \theta + \mathrm{const.}, \qquad c_v = \frac{R}{\gamma - 1}, \label{eq:state}
	\end{equation}
	where $R > 0$ is the specific gas constant, $\gamma > 1$ is the adiabatic exponent, and $c_v > 0$ is the specific heat at constant volume. Moreover, we assume that the transport coefficients $\mu$ (viscosity) and $\kappa$ (heat conductivity) depend on $\theta$ according to the power laws
	\begin{equation}
		\mu = \mu_0 \theta^\alpha, \qquad \kappa = \kappa_0 \theta^\beta, \label{eq:coeff}
	\end{equation}
	where $\mu_0, \kappa_0 > 0$ and $\alpha, \beta \ge 0$ are constants.
	
	The constitutive relations \eqref{eq:state}, \eqref{eq:coeff} are motivated by the kinetic theory of gases \cite{ChapmanCowling1970,VincentiKruger1975}. Specifically, when \eqref{eq:v}--\eqref{eq:e} is derived from the Boltzmann equation for a dilute monatomic gas via the Chapman--Enskog expansion, one obtains the ideal polytropic equation of state \eqref{eq:state} with $\gamma = \frac{5}{3}$. Furthermore, for molecules interacting via a repulsive inverse-power potential $r^{-a}$ ($a > 1$), the first Chapman--Enskog approximation yields \eqref{eq:coeff} with
	\begin{equation*}
		\mu = \mu_0 \theta^\alpha, \qquad \kappa = \kappa_0 \theta^\beta, \qquad \alpha = \beta = \frac{a + 4}{2a} \in \left(\frac{1}{2}, \infty\right);
	\end{equation*}
	the hard-sphere limit $a \to \infty$ corresponds to $\alpha = \beta = \frac{1}{2}$, whereas the Maxwellian-molecule case $a = 4$ gives $\alpha = \beta = 1$.
	
	In this paper, we study the Cauchy problem for \eqref{eq:v}--\eqref{eq:coeff} supplemented with the initial condition
	\begin{equation}
		(v(x,0), u(x,0), \theta(x,0)) = (v_0(x), u_0(x), \theta_0(x)), \qquad x \in \mathbb{R}, \label{eq:init}
	\end{equation}
	and the far-field condition
	\begin{equation}
		\lim_{|x| \to \infty} (v(x,t), u(x,t), \theta(x,t)) = (1, 0, \Theta), \qquad t > 0, \label{eq:farfield}
	\end{equation}
	where $\Theta > 0$ is a given constant representing the far-field temperature.
	
	For constant viscosity ($\alpha = 0$), significant progress has been made on the global well-posedness of \eqref{eq:v}--\eqref{eq:farfield} with large initial data. When $\alpha = \beta = 0$, Kazhikhov and Shelukhin \cite{KazhikhovShelukhin1977} first obtained the global existence of strong solutions on bounded intervals, and Kazhikhov \cite{Kazhikhov1982} extended this result to unbounded domains (cf. \cite{Kanel1968,KawashimaNishida1981,OkadaKawashima1983,AntontsevKazhikhovMonakhov1990,AmosovZlotnik1992,ZlotnikAmosov1997,ChenHoffTrivisa2000,MatsumuraNishihara2004} for related global existence and stability results). For the case $\alpha = 0$ and $\beta > 0$, global weak solutions on bounded intervals were constructed by Jenssen and Karper \cite{JenssenKarper2010} for $0 \le \beta < \frac{3}{2}$ (cf. \cite{Dafermos1982,Kawohl1985}), while global strong solutions were established by Pan and Zhang \cite{PanZhang2015} on bounded intervals and by Li, Shu, and Xu \cite{LiShuXu2020} on unbounded domains.
	
	Concerning the large-time behavior of solutions for $\alpha = 0$, Huang and Shi \cite{HuangShi2020} proved nonlinear exponential stability on bounded intervals for any $\beta > 0$ (extending the classical case $\beta = 0$). On unbounded domains, Jiang \cite{Jiang1998,Jiang1999,Jiang2002} first obtained uniform-in-time positive lower and upper bounds for the specific volume and large-time convergence when $\alpha = \beta = 0$; subsequently, Li and Liang \cite{LiLiang2016} established uniform-in-time bounds for the temperature and asymptotic stability for arbitrarily large initial data. More recently, Li and Xu \cite{LiXu2026} extended these uniform-in-time estimates and large-time stability results to the degenerate heat-conductivity case $\alpha = 0$, $\beta > 0$ (cf. \cite{NishiharaYangZhao2004,TanYangZhaoZou2013,WanWangZou2016,LiLiu2026} for related large-data stability and coupled-system results). For density-dependent degenerate viscosity $\mu = \mu(v)$, extensive progress has also been achieved on global existence and vacuum dynamics (cf. \cite{LiuXinYang1998,YangZhu2002,BreschDesjardins2007,LiLiXin2008,MelletVasseur2008,Haspot2014}).
	
	For temperature-dependent viscosity ($\alpha \neq 0$), however, much less is known. As noted by Jenssen and Karper \cite{JenssenKarper2010}:
	\begin{quote}
		``Much effort has been invested in generalizing this approach to other cases and in particular to models satisfying \eqref{eq:coeff}. This has proved to be challenging. Temperature dependence of the viscosity $\mu$ has turned out to be especially problematic.''
	\end{quote}
	To our knowledge, existing global large-data results in one space dimension for $\alpha > 0$ fall into three classes:
	\begin{itemize}
		\item[(i)] {$\gamma - 1$ is sufficiently small:} global classical solutions of Nishida--Smoller type \cite{NishidaSmoller1973,Liu1977,Temple1981} for the Cauchy problem, established by Liu, Yang, Zhao, and Zou \cite{LiuYangZhaoZou2014};
		\item[(ii)] {$|\alpha|$ is sufficiently small:} global smooth or strong solutions obtained by Wang and Zhao \cite{WangZhao2016} for density-degenerate coefficients $\mu, \kappa \propto h(v)\theta^\alpha$, and for pure power laws \eqref{eq:coeff} by Sun, Zhang, and Zhao \cite{SunZhangZhao2021} on bounded intervals and by Dong and Guo \cite{DongGuo2025} for the Cauchy problem;
		\item[(iii)]the equilibrium temperature is sufficiently large: global strong solutions \textup{(}allowing initial vacuum\textup{)} on a bounded interval with fixed boundary temperature, established recently by Li, Lu, and Shang \cite{LiLuShang2026b} via a shifted initial-layer weight and symmetrized material-derivative estimates under the exponent condition $\alpha > 2$ and $\beta > 2\alpha + 4$.
	\end{itemize}
	However, none of (i)--(iii) covers the physical constitutive laws \eqref{eq:state}--\eqref{eq:coeff} derived from the Chapman--Enskog expansion, where $\gamma = \frac{5}{3}$ and $\alpha = \beta \ge \frac{1}{2}$. In particular, the restriction $\beta > 2\alpha + 4$ in (iii) excludes the diagonal $\alpha = \beta$, and the analysis there relies on a bounded domain with fixed boundary temperature.
	In this paper, we show that when the far-field temperature $\Theta$ is sufficiently large, the Cauchy problem \eqref{eq:v}--\eqref{eq:farfield} admits a unique global strong solution that converges to equilibrium as $t \to \infty$ for arbitrarily large initial perturbations, covering in particular the monatomic inverse-power-potential case $\gamma = \frac{5}{3}$ and $\alpha = \beta > \frac{1}{2}$. Our main result is stated as follows.
	
	\begin{theorem}\label{thm:main}
		Suppose that the exponents $\alpha$ and $\beta$ satisfy
		\begin{equation}
			\alpha \ge \frac{1}{2}, \qquad \beta \ge 0, \qquad \alpha + \beta > 1. \label{eq:range}
		\end{equation}
		Fix constants $K_0 \ge 1$ and $0 < \underline{v} \le 1 \le \overline{v}$. Then there exists a sufficiently large constant $\Theta_0 \ge 2$, depending only on $\mu_0, \kappa_0, \alpha, \beta, R, c_v, K_0, \underline{v}$, and $\overline{v}$, such that whenever the far-field temperature satisfies $\Theta \ge \Theta_0$ and the initial data $(v_0, u_0, \theta_0)$ satisfy
		\begin{equation}
			\|(v_0 - 1, u_0, \theta_0 - \Theta)\|_{H^2(\mathbb{R})} \le K_0, \qquad \underline{v} \le v_0(x) \le \overline{v}, \qquad x \in \mathbb{R}, \label{eq:init-cond}
		\end{equation}
		the Cauchy problem \eqref{eq:v}--\eqref{eq:farfield} admits a unique global strong solution $(v, u, \theta)$ satisfying, for any $T > 0$,
		\begin{equation}
			\begin{cases}
				v - 1,\ u,\ \theta - \Theta \in C([0,T]; H^1(\mathbb{R})),\\
				v_t \in C([0,T]; L^2(\mathbb{R})) \cap L^2(0,T; H^1(\mathbb{R})),\\
				u_t,\ \theta_t,\ v_{xt},\ u_{xx},\ \theta_{xx} \in L^2(\mathbb{R} \times (0,T)).
			\end{cases} \label{eq:strongclass}
		\end{equation}
		Moreover, there exist a positive constant $C_*$, depending only on $\mu_0, \kappa_0, \alpha, \beta, R, c_v, K_0, \underline{v}$, and $\overline{v}$ \textup{(}independent of $t$ and $\Theta$\textup{)}, and a positive constant $\mathcal{M}(\Theta)$, depending on $\Theta$ and the same parameters \textup{(}independent of $t$\textup{)}, such that
		\begin{equation}
			C_*^{-1} \le v(x,t) \le C_*, \qquad \frac{3}{4}\Theta \le \theta(x,t) \le \frac{5}{4}\Theta, \qquad \text{for all } (x,t) \in \mathbb{R} \times [0,\infty), \label{eq:globalstates}
		\end{equation}
		and
		\begin{equation}
			\sup_{0 \le t < \infty} \|(v - 1, u, \theta - \Theta)(t)\|_{H^1(\mathbb{R})}^2 + \int_0^\infty \left(\|v_x\|_2^2 + \|(u_x, \theta_x)\|_{H^1(\mathbb{R})}^2 + \|(u_t, \theta_t)\|_2^2\right) \mathrm{d}t \le \mathcal{M}(\Theta). \label{eq:globalenergy}
		\end{equation}
		In addition, the following large-time behavior holds:
		\begin{equation}
			\lim_{t \to \infty} \left(\|(v - 1, u, \theta - \Theta)(t)\|_p + \|(v_x, u_x, \theta_x)(t)\|_2\right) = 0, \label{eq:decay}
		\end{equation}
		for any $p \in (2,\infty]$.
	\end{theorem}
	
	\begin{remark}\label{rem:physical}
		In contrast to earlier global large-data results for temperature-dependent viscosity $\alpha > 0$, which require either $\gamma - 1$ to be sufficiently small \cite{LiuYangZhaoZou2014}, $|\alpha|$ to be sufficiently small \cite{WangZhao2016,SunZhangZhao2021,DongGuo2025}, or the restricted exponent range $\alpha > 2$, $\beta > 2\alpha + 4$ on bounded intervals \cite{LiLuShang2026b}, Theorem~\ref{thm:main} imposes no smallness restriction on $\gamma - 1 > 0$, $\alpha$, or $\beta$ within the exponent range \eqref{eq:range}. In particular, it applies to the physically realistic monatomic ideal gas \textup{(}$\gamma = \frac{5}{3}$\textup{)} with transport coefficients $\alpha = \beta = \frac{a + 4}{2a}$ derived from the Boltzmann equation for repulsive inverse-power potentials $r^{-a}$ \textup{(}$1 < a < \infty$\textup{)}, covering both soft and hard potentials, including Maxwellian molecules \textup{(}$\alpha = \beta = 1$\textup{)}. Moreover, \eqref{eq:range} allows constant heat conductivity $\beta = 0$ whenever $\alpha > 1$, as well as any thermal conductivity exponent $\beta > \frac{1}{2}$ for every $\alpha \ge \frac{1}{2}$.
	\end{remark}

	\begin{remark}\label{rem:ibvp}
		The conclusions of Theorem~\ref{thm:main} remain valid, with the same proof, for the two initial-boundary value problems on the half-line $\Omega = (0,\infty)$ subject to the far-field condition $ \lim\limits_{x \to \infty}(v, u, \theta)(x,t) = (1, 0, \Theta)$ and either the thermally insulated boundary condition
		\begin{equation*}
			u(0,t) = 0, \qquad \theta_x(0,t) = 0, \qquad t > 0,
		\end{equation*}
		or the isothermal boundary condition
		\begin{equation*}
			u(0,t) = 0, \qquad \theta(0,t) = \Theta, \qquad t > 0,
		\end{equation*}
		provided the initial data satisfy \eqref{eq:init-cond} on $(0,\infty)$ and the corresponding compatibility conditions at $x = 0$. Indeed, in both cases all boundary terms at $x = 0$ arising from integration by parts vanish identically, and the one-dimensional Gagliardo--Nirenberg inequalities \eqref{eq:GN} hold on $(0,\infty)$.
	\end{remark}
	
	We now outline the main difficulties of the analysis and the key ideas behind the proof of Theorem~\ref{thm:main}.
	The core of the proof is to establish uniform positive lower and upper bounds on the specific volume $v(x,t)$ and the absolute temperature $\theta(x,t)$. Motivated by \cite{LiLuShang2026b}, our main idea is to exploit the largeness of the far-field temperature $\Theta$ to drive these estimates. Compared with the constant-viscosity case $\alpha = 0$, the variable viscosity $\mu(\theta) = \theta^\alpha$ introduces strongly nonlinear derivative couplings in the first-order and higher-order energy estimates, such as
	\begin{equation*}
		\int_{\mathbb{R}} \frac{\mu'(\theta)}{v}\,\theta_t u_x^2\,\mathrm{d}x,
	\end{equation*}
	which cannot be controlled directly by the basic relative entropy estimate of Lemma~\ref{lem:basic-energy}. Moreover, differentiating $\mu(\theta)$ produces additional temperature-derivative terms, so the classical Kazhikhov representation no longer applies directly. At the same time, for large $\Theta$, the pressure, viscosity, and heat conductivity scale as $\Theta$, $\Theta^\alpha$, and $\Theta^\beta$: high temperature strengthens dissipation while amplifying nonlinear terms and weighted initial energies. We must therefore track the exact $\Theta$-dependence of every estimate, using negative powers of $\Theta$ to absorb nonlinearities while keeping the final bounds on $v$ independent of $\Theta$. Setting $n = \max\{\alpha,\, 2 - \alpha\}$, we partition \eqref{eq:range} into three cases according to the scaling balance:
	\begin{equation*}
		\begin{aligned}
			\textup{Case (I):}\quad &\alpha > \frac{1}{2},\quad 0 \le \beta \le n + 1,\quad \alpha + \beta > 1,\\
			\textup{Case (II):}\quad &\alpha > \frac{1}{2},\quad \beta > n + 1,\\
			\textup{Case (III):}\quad &\alpha = \frac{1}{2},\quad \beta > \frac{1}{2}.
		\end{aligned}
	\end{equation*}
	In each case, all provisional state bounds and bootstrap constants are fixed solely in terms of the initial data before choosing $\Theta_0$, avoiding any circular dependence between $\Theta_0$ and the a priori bounds.
	
	In Case~\textup{(I)}, the basic relative entropy provides only time-integrated control of $\theta_x$, which cannot directly improve the pointwise bounds on $\theta$, whereas invoking higher-order bounds on $v_x$ prematurely inside the velocity and temperature estimates would create circular couplings. To break this coupling, we introduce the relative effective viscous flux \eqref{eq:fluxdef},
	\begin{equation*}
		F = \frac{\theta^\alpha}{v}u_x - \left(\frac{\theta}{v} - \Theta\right), \qquad F_x = u_t,
	\end{equation*}
	which, together with one-dimensional interpolation, controls $\|u_x\|_\infty$ under \eqref{eq:apriori} without using $v_x$, as established in Lemma~\ref{lem:basic-flux}. At the first-order level, Lemma~\ref{mc:lem:energy} yields
	\begin{equation*}
		\begin{aligned}
			&\sup_{0 \le t \le T}\left(\Theta^\alpha\|u_x(t)\|_2^2 + \Theta^{\beta - 1}\|\theta_x(t)\|_2^2\right) 
 + \int_0^T\left(\|u_t\|_2^2 + \Theta^{-1}\|\theta_t\|_2^2\right)\mathrm{d}t \le C\Theta^n,
		\end{aligned}
	\end{equation*}
	where every nonlinear remainder carries a negative power $\Theta^{-\delta_1}$ with $\delta_1 = \min\{\frac{2\alpha - 1}{3}, 1\} > 0$, enabling closure for large $\Theta$. To sharpen the temperature bounds, we use the basic energy estimate to define a bad-time set $\mathcal{B}$ with $|\mathcal{B}| \le C\Theta^{-\beta}$, as given by \eqref{mc:Bmeas} in Lemma~\ref{mc:lem:closure}; outside $\mathcal{B}$, interpolation gives $\|\theta(t) - \Theta\|_\infty \le \frac{1}{8}\Theta$, while on each connected interval where $|\theta - \Theta| > \frac{1}{8}\Theta$, upper and lower maximum-principle truncations keep the temperature increment within the admissible margin. Notably, $|\mathcal{B}|$ need not vanish as $\Theta \to \infty$: when $\beta = 0$, the decisive small factor comes from $\Theta^{1 - \alpha}|\mathcal{B}| \le C\Theta^{1 - \alpha - \beta}$ together with negative powers from the first-order energy, which is precisely where $\alpha + \beta > 1$ enters. With \eqref{mc:temp_tight} in hand, setting $g = F/\theta^\alpha$ turns the mass equation into
	\begin{equation*}
		v_t + \left(\frac{\Theta}{\theta^\alpha} - g\right)v = \theta^{1 - \alpha},
	\end{equation*}
	and we establish via \eqref{mc:gint} in Lemma~\ref{mc:lem:closure} that
	\begin{equation*}
		\left|\int_s^t g(x,r)\,\mathrm{d}r\right| \le \frac{1}{8}\int_s^t \frac{\Theta}{\theta^\alpha(x,r)}\,\mathrm{d}r + \xi_\Theta, \qquad \xi_\Theta \to 0 \quad \text{as } \Theta \to \infty.
	\end{equation*}
	Inserting this into the Duhamel representation contracts the pointwise bounds on $v$ via the damping term, after which Lemma~\ref{mc:lem:vx} recovers the $v_x$ estimate and second-order dissipation for $(u, \theta)$, completing Case~\textup{(I)} in Proposition~\ref{mc:prop:main}.
	
	In Case~\textup{(II)}, where $\beta > n + 1$, the normalized initial thermal gradient energy from Case~\textup{(I)} carries the growing factor $\Theta^{\beta - 1 - n}\|\theta_{0x}\|_2^2$ and cannot be bounded uniformly in $\Theta$ by the initial $H^2$ norm. To resolve this initial-layer mismatch, we set $\ell = (1 - \alpha)_+$, $t_* = \Theta^{-\ell}$, and $\tau = \Theta^{1 - \beta}$, and introduce the shifted Lipschitz time weight \eqref{hc:weight}:
	\begin{equation*}
		\sigma(t) = \min\{t_*,\, t + \tau\}.
	\end{equation*}
	The shift $\tau > 0$ gives $\sigma(0)\Theta^{\beta - 2}\|\theta_{0x}\|_2^2 = \Theta^{-1}\|\theta_{0x}\|_2^2$ and keeps the initial weighted time-derivative energy uniformly bounded by Lemma~\ref{hc:lem:initial}, while beyond the initial layer $\sigma(t)$ saturates at $t_* > 0$, preserving large-time dissipation. Differentiating the momentum and temperature equations in time and testing against $\Theta u_t$ and $\theta_t$, respectively, cancels the two leading pressure-coupling terms, as in \eqref{hc:sym_id} of Lemma~\ref{hc:lem:energy}, into
	\begin{equation*}
		\int_{\mathbb{R}} \frac{\Theta - \theta}{v}\,\theta_t u_{xt}\,\mathrm{d}x,
	\end{equation*}
	which is controlled by the relative temperature deviation. Combining the weighted first-order and time-derivative estimates closes the uniform-in-time energy bounds in Lemma~\ref{hc:lem:energy}, and interpolation immediately contracts the temperature bounds. For $v$, we retain the Duhamel representation above and split the time integral of $g$ at $t_*$: on $[0, t_*]$ we apply weighted H\"older inequalities using the integrability of negative powers of $\sigma(t)$, while on $[t_*, T]$ we use $\sigma(t) \equiv t_*$. This recovers the damping-plus-small-remainder flux bound, yields $\Theta$-independent bounds on $v$, and closes the $v_x$ estimate and second-order dissipation as in Lemma~\ref{mc:lem:vx}, which is summarized in Proposition~\ref{hc:prop:closure}.
	
	In Case~\textup{(III)}, where $\alpha = \frac{1}{2}$ and $\beta > \frac{1}{2}$, the negative powers of $\Theta$ driven by $2\alpha - 1 > 0$ vanish, so the absorption mechanism for $\alpha > \frac{1}{2}$ no longer applies. Instead, we introduce the acoustic rescaling
	\begin{equation*}
		\tilde{t} = \Theta^{1/2}t, \qquad \tilde{u} = \Theta^{-1/2}u, \qquad \tilde{\theta} = \Theta^{-1}\theta,
	\end{equation*}
	which normalizes the background viscosity factor to $1$ while leaving the large parameter $\Lambda = \Theta^{\beta - 1/2} \gg 1$ in the heat conductivity. Strong heat conduction then suppresses relative temperature oscillations and controls the variable-viscosity remainder. Specifically, splitting the rescaled stress around unit viscosity gives \eqref{cr:stress}:
	\begin{equation*}
		\tilde{u}_{\tilde{t}} = \left(\frac{\tilde{u}_x}{v} - \frac{\tilde{\theta}}{v} + r\right)_x, \qquad r = \frac{(\tilde{\theta}^{1/2} - 1)\tilde{u}_x}{v}.
	\end{equation*}
	Under a provisional energy bound $K_3$, the basic entropy estimate and interpolation yield \eqref{cr:oscM}--\eqref{cr:rint} in Lemma~\ref{cr:lem:r}:
	\begin{equation*}
		\int_0^{\tilde{T}} \|\tilde{\theta} - 1\|_\infty^4\,\mathrm{d}\tau \le C K_3\Lambda^{-1}, \qquad \int_s^{\tilde{t}} \|r(\tau)\|_\infty\,\mathrm{d}\tau \le \varepsilon(\tilde{t} - s) + C_\varepsilon K_3^{7/3}\Lambda^{-1/3},
	\end{equation*}
	which allows the cumulative growth of $r$ on any time interval to be absorbed into the exponential factor of the specific-volume identity. Combining a localized Kazhikhov-type representation with remainder on unit intervals $[N, N + 1]$ and the local-mean control from the basic entropy yields in Lemma~\ref{cr:lem:vbounds} lower and upper bounds \eqref{cr:vbounds} on $v$ independent of $K_3$, $\tilde{T}$, and $\Theta$. We then close the higher-order estimates for $v_x$, $\tilde{u}_x$, and $\tilde{\theta}_x$ successively in Lemmas~\ref{cr:lem:vx}--\ref{cr:lem:temp}, contract the temperature and energy bounds, and choose $\Theta$ sufficiently large after fixing $K_3$ to complete the bootstrap in Proposition~\ref{cr:prop:closure}.
	
	In all three cases, these uniform a priori bounds combine with local well-posedness by a standard continuation argument to yield global existence, and the large-time behavior \eqref{eq:decay} then follows in Section~\ref{sec:continuation}.
	
	The remainder of the paper is organized as follows. Section~\ref{sec:overdamped} establishes the uniform a priori estimates for $\alpha > \frac{1}{2}$, presenting the basic relative entropy and effective viscous flux estimates in Subsection~\ref{sec:basic}, Case~\textup{(I)} in Subsection~\ref{sec:moderate_beta}, and Case~\textup{(II)} in Subsection~\ref{sec:high_beta}. Section~\ref{sec:critical} treats Case~\textup{(III)}, and Section~\ref{sec:continuation} proves the large-time behavior \eqref{eq:decay}.

	\medskip
	\noindent\textbf{Notation.}
	Throughout the paper, $L^p = L^p(\mathbb{R})$ ($1 \le p \le \infty$) and $H^k = W^{k,2}(\mathbb{R})$ ($k \in \mathbb{N}$) denote the standard Lebesgue and Sobolev spaces on $\mathbb{R}$, with norms $\|f\|_p = \|f\|_{L^p(\mathbb{R})}$ and $\|f\|_{H^k} = \|f\|_{H^k(\mathbb{R})}$. For a tuple of functions $(f_1, \dots, f_j)$ in a Banach space $X$, we abbreviate $\|(f_1, \dots, f_j)\|_X \triangleq \bigl(\sum_{i=1}^j \|f_i\|_X^2\bigr)^{1/2}$.  For $a \in \mathbb{R}$, $a_+ \triangleq \max\{a, 0\}$ denotes its positive part; for a measurable set $E \subset [0, \infty)$, $|E|$ denotes its Lebesgue measure and $\mathbf{1}_E$ its characteristic function. Throughout the paper, $C, c > 0$ denote generic constants that are always independent of the time horizon $T$, the far-field temperature $\Theta$, and any bootstrap constant; specifically, they depend only on $\alpha$ and $\beta$ in Section~\ref{sec:overdamped}, and on $\beta, K_0, \underline{v}, \overline{v}$ in Section~\ref{sec:critical}. The constants such as $C_j, \bar{C}_j$ follow the same convention unless additional dependence is indicated in parentheses (e.g., $C_2(K_0, \underline{v}, m, M)$), while $C_\varepsilon$ denotes a positive constant depending additionally on $\varepsilon > 0$.

	\section{Proof of Theorem~\ref{thm:main}: the case \texorpdfstring{$\alpha > \frac{1}{2}$, $\alpha + \beta > 1$}{alpha > 1/2, alpha + beta > 1}}\label{sec:overdamped}
	
	Let $T > 0$ be fixed, and assume that $(v, u, \theta)$ is a strong solution to the Cauchy problem \eqref{eq:v}--\eqref{eq:farfield} on $\mathbb{R} \times [0, T]$ belonging to \eqref{eq:strongclass} with initial data satisfying \eqref{eq:init-cond}. For simplicity of notation, we present the proof
	for $\mu_0=\kappa_0=R=c_v=1$.
	The argument extends to arbitrary fixed positive
	constants $\mu_0,\kappa_0,R$ and $c_v$,
	with the constants in the estimates depending
	additionally on these parameters.
	
	We write $\mu' = \mu'(\theta)$ and $\kappa' = \kappa'(\theta)$ for temperature derivatives, and define
	\begin{equation*}
		\Phi(z) \triangleq z - \log z - 1, \qquad z > 0.
	\end{equation*}
	We will repeatedly use the one-dimensional Gagliardo--Nirenberg inequalities
	\begin{equation}
		\|f\|_\infty^2 \le 2 \|f\|_2 \|f_x\|_2, \qquad \|f\|_p \le C_p \|f\|_2^{\frac{1}{2} + \frac{1}{p}} \|f_x\|_2^{\frac{1}{2} - \frac{1}{p}}, \qquad 2 < p \le \infty, \label{eq:GN}
	\end{equation}
	valid for all $f \in H^1(\mathbb{R})$.
	
	Let $C_S > 0$ denote the constant in the Sobolev embedding $H^1(\mathbb{R}) \hookrightarrow L^\infty(\mathbb{R})$. By \eqref{eq:init-cond}, whenever
	\begin{equation}
		\Theta \ge \max\{2,\, 8 C_S K_0\}, \label{eq:initTheta}
	\end{equation}
	the initial data satisfy
	\begin{equation}
		\underline{v} \le v_0(x) \le \overline{v}, \qquad \frac{7}{8}\Theta \le \theta_0(x) \le \frac{9}{8}\Theta, \qquad x \in \mathbb{R}. \label{eq:initbounds}
	\end{equation}
	
	In this section, we establish uniform-in-time a priori estimates for $\alpha > \frac{1}{2}$ and $\alpha + \beta > 1$. Setting
	\begin{equation}
		n \triangleq \max\{\alpha, 2 - \alpha\}, \label{eq:ndef}
	\end{equation}
	we present the basic estimates in Subsection~\ref{sec:basic}, the case $0 \le \beta \le n + 1$ in Subsection~\ref{sec:moderate_beta}, and the case $\beta > n + 1$ in Subsection~\ref{sec:high_beta}. Throughout this section, we fix constants $m$ and $M$ satisfying
	\begin{equation}
		0 < m \le \frac{1}{4}\underline{v} < 1 < 4\overline{v} \le M, \label{eq:mM}
	\end{equation}
	and assume that \eqref{eq:initTheta} and the a priori assumption
	\begin{equation}
		m \le v(x,t) \le M, \qquad \frac{1}{4}\Theta \le \theta(x,t) \le 4\Theta, \qquad (x,t) \in \mathbb{R} \times [0, T]. \label{eq:apriori}
	\end{equation}

	\subsection{Basic estimates}\label{sec:basic}
	
	In view of \eqref{eq:apriori}, the transport coefficients and their derivatives satisfy
	\begin{equation}
		c \Theta^\alpha \le \mu(\theta) \le C \Theta^\alpha, \quad c \Theta^\beta \le \kappa(\theta) \le C \Theta^\beta, \quad |\mu^{(j)}(\theta)| \le C \Theta^{\alpha - j}, \quad |\kappa^{(j)}(\theta)| \le C \Theta^{\beta - j} \label{eq:apriori-coeff}
	\end{equation}
	for $j = 1, 2$.
	
	First, multiplying \eqref{eq:u} by $u$, using \eqref{eq:v} and \eqref{eq:state}, and subtracting the resulting mechanical energy equation from \eqref{eq:e}, we obtain
	\begin{equation}
		\theta_t + \frac{\theta}{v} u_x = \left(\frac{\theta^\beta \theta_x}{v}\right)_x + \frac{\theta^\alpha u_x^2}{v}. \label{eq:theta}
	\end{equation}
	Define the relative energy density and total relative energy by
	\begin{equation}
		\eta(x,t) \triangleq \frac{1}{2} u^2 + \Theta \Phi(v) + \Theta \Phi\!\left(\frac{\theta}{\Theta}\right), \qquad \mathcal{E}(t) \triangleq \int_{\mathbb{R}} \eta(x,t)\,\mathrm{d}x. \label{eq:basic-Edef}
	\end{equation}
	
	We begin with the following basic energy estimate.
	
	\begin{lemma}\label{lem:basic-energy}
		For every $0 \le t \le T$, it holds that
		\begin{equation}
			\mathcal{E}(t) + \Theta \int_0^t \int_{\mathbb{R}} \left(\frac{\theta^{\alpha - 1}}{v} u_x^2 + \frac{\theta^{\beta - 2}}{v} \theta_x^2\right) \mathrm{d}x\,\mathrm{d}s = \mathcal{E}(0). \label{eq:basic-id}
		\end{equation}
		Moreover, under the assumptions of Theorem~\ref{thm:main} and the a priori assumption \eqref{eq:apriori}, we have, for all $t \in [0, T]$,
		\begin{equation}
			\|v(t) - 1\|_2^2 + \Theta^{-1}\|u(t)\|_2^2 + \Theta^{-2}\|\theta(t) - \Theta\|_2^2 + \int_0^t D_0(s)\,\mathrm{d}s \le C K_0^2 \underline{v}^{-2} M^2, \label{eq:basic-est}
		\end{equation}
		where $D_0(t) \triangleq \Theta^{\alpha - 1}\|u_x(t)\|_2^2 + \Theta^{\beta - 2}\|\theta_x(t)\|_2^2$.
	\end{lemma}
	
	\begin{proof}
		Multiplying \eqref{eq:v}, \eqref{eq:u}, and \eqref{eq:theta} by $\Theta\left(1 - \frac{1}{v}\right)$, $u$, and $1 - \frac{\Theta}{\theta}$, respectively, and adding the resulting identities, we have
		\begin{equation}
			\eta_t + J_x + \Theta\left(\frac{\theta^{\alpha - 1}}{v} u_x^2 + \frac{\theta^{\beta - 2}}{v} \theta_x^2\right) = 0, \label{eq:loc-ent}
		\end{equation}
		where
		\begin{equation}
			J \triangleq \left(\frac{\theta}{v} - \Theta\right) u - \frac{\theta^\alpha}{v} u u_x - \left(1 - \frac{\Theta}{\theta}\right)\frac{\theta^\beta}{v}\theta_x. \label{eq:basic-flux-J}
		\end{equation}
		The boundary terms at infinity are handled by a standard cutoff argument, using the finite-time bounds and regularity~\eqref{eq:strongclass} of the solution. Integrating \eqref{eq:loc-ent} over $\mathbb{R} \times (0, t)$ therefore yields \eqref{eq:basic-id}.
		
		Next, under \eqref{eq:mM}--\eqref{eq:apriori}, we have
		\begin{equation}
			\frac{(v - 1)^2}{2 M^2} \le \Phi(v) \le \frac{(v - 1)^2}{2 m^2}, \qquad \frac{(\theta - \Theta)^2}{32 \Theta^2} \le \Phi\!\left(\frac{\theta}{\Theta}\right) \le \frac{8(\theta - \Theta)^2}{\Theta^2}. \label{eq:Phi-bounds}
		\end{equation}
		Integrating \eqref{eq:Phi-bounds} over $\mathbb{R}$ yields
		\begin{equation}
			\begin{aligned}
				&\frac{1}{2}\|u(t)\|_2^2 + \frac{\Theta}{2 M^2}\|v(t) - 1\|_2^2 + \frac{1}{32 \Theta}\|\theta(t) - \Theta\|_2^2 \\
				&\quad \le \mathcal{E}(t) \le \frac{1}{2}\|u(t)\|_2^2 + \frac{\Theta}{2 m^2}\|v(t) - 1\|_2^2 + \frac{8}{\Theta}\|\theta(t) - \Theta\|_2^2.
			\end{aligned} \label{eq:basic-coerc}
		\end{equation}
		At $t = 0$, using \eqref{eq:init-cond}, \eqref{eq:initTheta}, \eqref{eq:initbounds}, and $0 < \underline{v} \le 1$, we obtain
		\begin{equation}
			\mathcal{E}(0) \le \frac{1}{2}\|u_0\|_2^2 + \frac{\Theta}{2\underline{v}^2}\|v_0 - 1\|_2^2 + \frac{32}{49\Theta}\|\theta_0 - \Theta\|_2^2 \le K_0^2 \underline{v}^{-2} \Theta. \label{eq:E0-bound}
		\end{equation}
		Finally, by \eqref{eq:apriori}--\eqref{eq:apriori-coeff},
		\begin{equation*}
			\frac{\theta^{\alpha - 1}}{v} \ge c M^{-1}\Theta^{\alpha - 1}, \qquad \frac{\theta^{\beta - 2}}{v} \ge c M^{-1}\Theta^{\beta - 2}.
		\end{equation*}
		Substituting these bounds together with \eqref{eq:basic-coerc}, \eqref{eq:E0-bound}, and $M > 1$ into \eqref{eq:basic-id} gives \eqref{eq:basic-est}.
	\end{proof}
	
	Next, introducing the relative effective viscous flux
	\begin{equation}
		F \triangleq \frac{\theta^\alpha}{v} u_x - \left(\frac{\theta}{v} - \Theta\right), \label{eq:fluxdef}
	\end{equation}
	we rewrite the momentum equation \eqref{eq:u} as $F_x = u_t$. Below we establish several estimates that will be used repeatedly in the following.
	
	\begin{lemma}\label{lem:basic-flux}
		Under the assumptions of Theorem~\ref{thm:main} and the a priori assumption \eqref{eq:apriori}, it holds for all $t \in [0, T]$ that
		\begin{align}
			\left\|\frac{\theta}{v} - \Theta\right\|_2^2 &\le C m^{-2} M^2 \Theta \mathcal{E}(t) \le C K_0^2 \underline{v}^{-2} m^{-2} M^2 \Theta^2, \label{eq:basic-presL2}\\
			\|F\|_\infty^2 &\le C m^{-1}\left(\Theta^\alpha \|u_x\|_2 + K_0 \underline{v}^{-1} M \Theta\right) \|u_t\|_2, \label{eq:basic-Finf}\\
			\intertext{and}
			\|u_x\|_\infty &\le C M \Theta^{1 - \alpha} + C m^{-1/2} M \Theta^{-\alpha/2} \|u_x\|_2^{1/2} \|u_t\|_2^{1/2} \nonumber\\
			&\quad + C K_0^{1/2} \underline{v}^{-1/2} m^{-1/2} M^{3/2} \Theta^{1/2 - \alpha} \|u_t\|_2^{1/2}. \label{eq:basic-uxinf}
		\end{align}
	\end{lemma}
	
	\begin{proof}
		First, noticing that
		\begin{equation*}
			\frac{\theta}{v} - \Theta = \frac{\theta - \Theta}{v} - \frac{\Theta(v - 1)}{v},
		\end{equation*}
		we deduce from \eqref{eq:mM}, \eqref{eq:apriori}, \eqref{eq:basic-coerc}, \eqref{eq:basic-id}, \eqref{eq:E0-bound}, and $M > 1$ that
		\begin{align*}
			\left\|\frac{\theta}{v} - \Theta\right\|_2^2 &\le \frac{2}{m^2}\left(\|\theta - \Theta\|_2^2 + \Theta^2\|v - 1\|_2^2\right) \\
			&\le \frac{4}{m^2}\left(16 + M^2\right)\Theta \mathcal{E}(t) \le C m^{-2} M^2 \Theta \mathcal{E}(t) \le C K_0^2 \underline{v}^{-2} m^{-2} M^2 \Theta^2,
		\end{align*}
		which proves \eqref{eq:basic-presL2}.
		
		Next, it follows from  \eqref{eq:apriori}, \eqref{eq:apriori-coeff}, \eqref{eq:fluxdef}, and \eqref{eq:basic-presL2} that
		\begin{equation*}
			\|F\|_2 \le \left\|\frac{\theta^\alpha}{v} u_x\right\|_2 + \left\|\frac{\theta}{v} - \Theta\right\|_2 \le C m^{-1}\left(\Theta^\alpha \|u_x\|_2 + K_0 \underline{v}^{-1} M \Theta\right).
		\end{equation*}
		Since $F_x = u_t$, applying \eqref{eq:GN} immediately yields \eqref{eq:basic-Finf}.
		
		Finally, rewriting \eqref{eq:fluxdef} as
		\begin{equation*}
			u_x = \frac{v}{\theta^\alpha} F + \frac{\theta - v\Theta}{\theta^\alpha},
		\end{equation*}
		we obtain from \eqref{eq:apriori}, \eqref{eq:apriori-coeff}, and \eqref{eq:basic-Finf} that
		\begin{align*}
			\|u_x\|_\infty &\le C M \Theta^{-\alpha}\|F\|_\infty + C M \Theta^{1 - \alpha}\\
			&\le C M \Theta^{1 - \alpha} + C m^{-1/2} M \Theta^{-\alpha/2}\|u_x\|_2^{1/2}\|u_t\|_2^{1/2} \\
			&\quad + C K_0^{1/2} \underline{v}^{-1/2} m^{-1/2} M^{3/2} \Theta^{1/2 - \alpha}\|u_t\|_2^{1/2},
		\end{align*}
		which gives \eqref{eq:basic-uxinf} and completes the proof of Lemma~\ref{lem:basic-flux}.
	\end{proof}

	\subsection{The case \texorpdfstring{$0 \le \beta \le n + 1$}{0 <= beta <= n + 1}}\label{sec:moderate_beta}
	
	We first consider the parameter range
	\begin{equation}
		\alpha > \frac{1}{2}, \qquad n = \max\{\alpha, 2 - \alpha\}, \qquad 0 \le \beta \le n + 1, \qquad \alpha + \beta > 1. \label{mc:range}
	\end{equation}
	
	Define the normalized first-order energy and dissipation functionals
	\begin{align}
		\mathcal{A}_n(t) &\triangleq \Theta^{\alpha - n}\|u_x(t)\|_2^2 + \Theta^{\beta - 1 - n}\|\theta_x(t)\|_2^2, \label{mc:An}\\
		\mathcal{D}_n(t) &\triangleq \Theta^{-n}\|u_t(t)\|_2^2 + \Theta^{-1 - n}\|\theta_t(t)\|_2^2, \label{mc:Dn}
	\end{align}
	and, for $t \in [0, T]$, set
	\begin{equation}
		Y(t) \triangleq \sup_{0 \le s \le t}\mathcal{A}_n(s) + \int_0^t \mathcal{D}_n(s)\,\mathrm{d}s. \label{mc:Yt}
	\end{equation}
	Since $\alpha - n \le 0$ and $\beta - 1 - n \le 0$ throughout \eqref{mc:range}, it follows from \eqref{eq:init-cond} and $\Theta \ge 2$ that
	\begin{equation}
		Y(0) = \mathcal{A}_n(0) \le K_0^2\left(\Theta^{\alpha - n} + \Theta^{\beta - 1 - n}\right) \le 2 K_0^2. \label{mc:initA}
	\end{equation}
	
	Fix a constant $K_1 \ge 1$ and assume the a priori energy bound
	\begin{equation}
		Y(T) \le K_1. \label{mc:barrier}
	\end{equation}
	We first establish the following first-order energy estimate for $u$ and $\theta$.
	
	\begin{lemma}\label{mc:lem:energy}
		Set $\delta_1 \triangleq \min\left\{\frac{2\alpha - 1}{3},\, 1\right\} > 0$ and
		\begin{equation}
			\Theta_1(K_0, \underline{v}, m, M, K_1) \triangleq \max\left\{2,\ 8 C_S K_0,\ \left(K_0^2 \underline{v}^{-2} m^{-4} M^4 (1 + K_1^2)\right)^{1/\delta_1}\right\}. \label{mc:Theta1}
		\end{equation}
		There exists a constant $C_1$, depending only on $\alpha$ and $\beta$ \textup{(}independent of $K_1, K_0, \underline{v}, \overline{v}, m, M, T$, and $\Theta$\textup{)}, such that if $\Theta \ge \Theta_1(K_0, \underline{v}, m, M, K_1)$ and the a priori assumptions \eqref{eq:apriori} and \eqref{mc:barrier} hold, then
		\begin{equation}
			Y(T) \le 2 C_1 K_0^2 \underline{v}^{-2} m^{-2} M^5 \triangleq C_2(K_0, \underline{v}, m, M), \label{mc:closedE}
		\end{equation}
		or equivalently,
		\begin{equation}
			\sup_{0 \le t \le T}\left(\Theta^\alpha \|u_x(t)\|_2^2 + \Theta^{\beta - 1}\|\theta_x(t)\|_2^2\right) + \int_0^T \left(\|u_t\|_2^2 + \Theta^{-1}\|\theta_t\|_2^2\right)\mathrm{d}t \le C_2(K_0, \underline{v}, m, M)\Theta^n. \label{mc:unscaledE}
		\end{equation}
	\end{lemma}
	
	\begin{proof}
		First, multiplying \eqref{eq:u} by $u_t$, integrating by parts over $\mathbb{R}$, and using $v_t = u_x$ in the pointwise identities
		\begin{align*}
			-\frac{\theta^\alpha}{v} u_x u_{xt} &= -\left(\frac{\theta^\alpha}{2v} u_x^2\right)_t + \frac{\alpha\theta^{\alpha - 1}\theta_t}{2v} u_x^2 - \frac{\theta^\alpha}{2v^2} u_x^3,\\
			\left(\frac{\theta}{v} - \Theta\right) u_{xt} &= \left[\left(\frac{\theta}{v} - \Theta\right) u_x\right]_t - \frac{\theta_t}{v} u_x + \frac{\theta}{v^2} u_x^2,
		\end{align*}
		we set $H_u(t) \triangleq \frac{1}{2}\int_{\mathbb{R}} \frac{\theta^\alpha}{v} u_x^2\,\mathrm{d}x - \int_{\mathbb{R}} \left(\frac{\theta}{v} - \Theta\right) u_x\,\mathrm{d}x$ to obtain
		\begin{equation}
			H_u'(t) + \|u_t\|_2^2 = -\int_{\mathbb{R}} \frac{\theta_t}{v} u_x\,\mathrm{d}x + \int_{\mathbb{R}} \frac{\theta}{v^2} u_x^2\,\mathrm{d}x - \frac{1}{2}\int_{\mathbb{R}} \frac{\theta^\alpha}{v^2} u_x^3\,\mathrm{d}x + \frac{\alpha}{2}\int_{\mathbb{R}} \frac{\theta^{\alpha - 1}\theta_t}{v} u_x^2\,\mathrm{d}x. \label{mc:Hu_id}
		\end{equation}
		Next, multiplying \eqref{eq:theta} by $\theta^\beta\theta_t$, integrating by parts over $\mathbb{R}$, and using $(\theta^\beta\theta_t)_x = (\theta^\beta\theta_x)_t$ together with $v_t = u_x$ in the identity
		\begin{equation*}
			-\frac{\theta^\beta\theta_x}{v}(\theta^\beta\theta_t)_x = -\frac{\theta^\beta\theta_x}{v}(\theta^\beta\theta_x)_t = -\left(\frac{\theta^{2\beta}}{2v}\theta_x^2\right)_t - \frac{\theta^{2\beta}}{2v^2} u_x \theta_x^2,
		\end{equation*}
		we set $J_\theta(t) \triangleq \frac{1}{2}\int_{\mathbb{R}} \frac{\theta^{2\beta}}{v}\theta_x^2\,\mathrm{d}x$ to obtain
		\begin{equation}
			J_\theta'(t) + \int_{\mathbb{R}} \theta^\beta \theta_t^2\,\mathrm{d}x = \int_{\mathbb{R}} \left(\frac{\theta^\alpha}{v} u_x^2 - \frac{\theta}{v} u_x\right)\theta^\beta \theta_t\,\mathrm{d}x - \frac{1}{2}\int_{\mathbb{R}} \frac{\theta^{2\beta}}{v^2} u_x \theta_x^2\,\mathrm{d}x. \label{mc:Jtheta_id}
		\end{equation}
		
		Multiplying \eqref{mc:Hu_id} by $\Theta^{-n}$ and \eqref{mc:Jtheta_id} by $\Theta^{-n - 1 - \beta}$, adding the resulting equalities, and using \eqref{eq:apriori} and \eqref{eq:apriori-coeff}, we arrive at
		\begin{equation}
			\frac{\mathrm{d}}{\mathrm{d}t}\left(\Theta^{-n} H_u + \Theta^{-n - 1 - \beta} J_\theta\right) + \Theta^{-n}\|u_t\|_2^2 + c \Theta^{-1 - n}\|\theta_t\|_2^2 \le \sum_{i=1}^5 I_i, \label{mc:raw}
		\end{equation}
		where
		\begin{align*}
			I_1 &\triangleq C m^{-1}\Theta^{-n}\|u_x\|_2\|\theta_t\|_2, &
			I_2 &\triangleq C m^{-2}\Theta^{1 - n}\|u_x\|_2^2,\\
			I_3 &\triangleq C m^{-2}\Theta^{\alpha - n}\|u_x\|_\infty\|u_x\|_2^2, &
			I_4 &\triangleq C m^{-1}\Theta^{\alpha - 1 - n}\|\theta_t\|_2\|u_x\|_\infty\|u_x\|_2,\\
			I_5 &\triangleq C m^{-2}\Theta^{\beta - 1 - n}\|u_x\|_\infty\|\theta_x\|_2^2.
		\end{align*}
		
		For every $s \in [0, T]$, the definition \eqref{mc:Yt} implies
		\begin{equation}
			\|u_x(s)\|_2^2 \le Y(T)\,\Theta^{n - \alpha}, \qquad \|\theta_x(s)\|_2^2 \le Y(T)\,\Theta^{n + 1 - \beta}. \label{mc:grad}
		\end{equation}
		Let $\varepsilon > 0$ be small. We estimate $I_1, \dots, I_5$ at $s \in [0, T]$ as follows.
		
		First, by Young's inequality and $1 - n \le \alpha - 1$,
		\begin{equation}
			I_1 + I_2 \le \varepsilon\Theta^{-1 - n}\|\theta_t\|_2^2 + C_\varepsilon m^{-2}\Theta^{1 - n}\|u_x\|_2^2 \le \varepsilon\mathcal{D}_n + C_\varepsilon m^{-2} D_0. \label{mc:I12}
		\end{equation}
		
		Next, for $I_3$, substituting \eqref{eq:basic-uxinf}, applying Young's inequality to the last two terms, and using $1 - n \le \alpha - 1$ together with \eqref{mc:grad}, we obtain
		\begin{align}
			I_3 &\le C m^{-2} M \Theta^{1 - n}\|u_x\|_2^2 + C m^{-5/2} M \Theta^{\frac{\alpha}{2} - n}\|u_x\|_2^{5/2}\|u_t\|_2^{1/2} \nonumber\\
			&\quad + C K_0^{1/2} \underline{v}^{-1/2} m^{-5/2} M^{3/2}\Theta^{\frac{1}{2} - n}\|u_x\|_2^2\|u_t\|_2^{1/2} \nonumber\\
			&\le 2\varepsilon\Theta^{-n}\|u_t\|_2^2 + C m^{-2} M D_0 + C_\varepsilon\Bigl(m^{-10/3} M^{4/3}\Theta^{\frac{2\alpha}{3} - n}\|u_x\|_2^{4/3} \nonumber\\
			&\qquad + K_0^{2/3} \underline{v}^{-2/3} m^{-10/3} M^2 \Theta^{\frac{2}{3} - n}\|u_x\|_2^{2/3}\Bigr)\|u_x\|_2^2 \nonumber\\
			&\le 2\varepsilon\mathcal{D}_n + C m^{-2} M D_0 + C_\varepsilon\Bigl(m^{-10/3} M^{4/3} Y(T)^{2/3}\Theta^{\frac{3 - n - 3\alpha}{3}} \nonumber\\
			&\qquad + K_0^{2/3} \underline{v}^{-2/3} m^{-10/3} M^2 Y(T)^{1/3}\Theta^{\frac{5 - 2n - 4\alpha}{3}}\Bigr)D_0. \label{mc:I3}
		\end{align}
		
		For $I_4$, applying Young's inequality yields
		\begin{align}
			I_4 &\le \varepsilon\Theta^{-1 - n}\|\theta_t\|_2^2 + C_\varepsilon m^{-2}\Theta^{2\alpha - 1 - n}\|u_x\|_\infty^2\|u_x\|_2^2 \nonumber\\
			&\le \varepsilon\mathcal{D}_n + C_\varepsilon m^{-2} M^2 \Theta^{1 - n}\|u_x\|_2^2 + C_\varepsilon m^{-3} M^2 \Theta^{\alpha - 1 - n}\|u_x\|_2^3\|u_t\|_2 \nonumber\\
			&\quad + C_\varepsilon K_0 \underline{v}^{-1} m^{-3} M^3 \Theta^{-n}\|u_x\|_2^2\|u_t\|_2 \nonumber\\
			&\le 3\varepsilon\mathcal{D}_n + C_\varepsilon m^{-2} M^2 D_0 + C_\varepsilon\left(m^{-6} M^4\Theta^{2\alpha - 2 - n}\|u_x\|_2^4 + K_0^2 \underline{v}^{-2} m^{-6} M^6\Theta^{-n}\|u_x\|_2^2\right)\|u_x\|_2^2 \nonumber\\
			&\le 3\varepsilon\mathcal{D}_n + C_\varepsilon m^{-2} M^2 D_0 + C_\varepsilon\left(m^{-6} M^4 Y(T)^2\Theta^{n - \alpha - 1} + K_0^2 \underline{v}^{-2} m^{-6} M^6 Y(T)\Theta^{1 - 2\alpha}\right)D_0. \label{mc:I4}
		\end{align}
		
		Finally, for $I_5$, substituting \eqref{eq:basic-uxinf}, using $\beta - n - \alpha \le \beta - 2$  on the first term, applying Young's inequality to the remaining two terms, and using \eqref{mc:grad} gives
		\begin{align}
			I_5 &\le C m^{-2} M \Theta^{\beta - n - \alpha}\|\theta_x\|_2^2 + C m^{-5/2} M \Theta^{\beta - 1 - n - \frac{\alpha}{2}}\|u_x\|_2^{1/2}\|u_t\|_2^{1/2}\|\theta_x\|_2^2 \nonumber\\
			&\quad + C K_0^{1/2} \underline{v}^{-1/2} m^{-5/2} M^{3/2}\Theta^{\beta - \frac{1}{2} - n - \alpha}\|u_t\|_2^{1/2}\|\theta_x\|_2^2 \nonumber\\
			&\le 2\varepsilon\mathcal{D}_n + C m^{-2} M D_0 + C_\varepsilon\Bigl(m^{-10/3} M^{4/3}\Theta^{\frac{4\beta - 4 - 3n - 2\alpha}{3}}\|u_x\|_2^{2/3}\|\theta_x\|_2^{2/3} \nonumber\\
			&\qquad + K_0^{2/3} \underline{v}^{-2/3} m^{-10/3} M^2\Theta^{\frac{4\beta - 2 - 3n - 4\alpha}{3}}\|\theta_x\|_2^{2/3}\Bigr)\|\theta_x\|_2^2 \nonumber\\
			&\le 2\varepsilon\mathcal{D}_n + C m^{-2} M D_0 + C_\varepsilon\Bigl(m^{-10/3} M^{4/3} Y(T)^{2/3}\Theta^{\frac{3 - n - 3\alpha}{3}} \nonumber\\
			&\qquad + K_0^{2/3} \underline{v}^{-2/3} m^{-10/3} M^2 Y(T)^{1/3}\Theta^{\frac{5 - 2n - 4\alpha}{3}}\Bigr)D_0. \label{mc:I5}
		\end{align}
		
		Direct inspection of the two cases $\frac{1}{2} < \alpha \le 1$ ($n = 2 - \alpha$) and $\alpha > 1$ ($n = \alpha$) shows that all four remainder exponents in \eqref{mc:I3}--\eqref{mc:I5} satisfy
		\begin{equation*}
			\max\left\{\frac{3 - n - 3\alpha}{3},\ \frac{5 - 2n - 4\alpha}{3},\ n - \alpha - 1,\ 1 - 2\alpha\right\} \le -\min\left\{\frac{2\alpha - 1}{3},\, 1\right\} = -\delta_1 < 0.
		\end{equation*}
		Substituting \eqref{mc:I12}--\eqref{mc:I5} into \eqref{mc:raw}, choosing $\varepsilon > 0$ sufficiently small, and noticing $Y(T)^{1/3}, Y(T)^{2/3}, Y(T), Y(T)^2 \le 1 + Y(T)^2$ together with $0 < m < 1 < M$, $0 < \underline{v} \le 1$, and $K_0 \ge 1$, we obtain for all $s \in [0, T]$,
		\begin{equation}
			\frac{\mathrm{d}}{\mathrm{d}s}\left(\Theta^{-n} H_u + \Theta^{-n - 1 - \beta} J_\theta\right) + c \mathcal{D}_n \le C m^{-2} M^2\left(1 + K_0^2 \underline{v}^{-2} m^{-4} M^4\bigl(1 + Y(T)^2\bigr)\Theta^{-\delta_1}\right) D_0. \label{mc:diff}
		\end{equation}
		
		Thanks to Cauchy's inequality, \eqref{eq:apriori}--\eqref{eq:apriori-coeff}, and \eqref{eq:basic-presL2}, we have
		\begin{align*}
			\left|\Theta^{-n}\int_{\mathbb{R}} \left(\frac{\theta}{v} - \Theta\right) u_x\,\mathrm{d}x\right| &\le \frac{1}{4}\Theta^{-n}\int_{\mathbb{R}} \frac{\theta^\alpha}{v} u_x^2\,\mathrm{d}x + C M \Theta^{-\alpha - n}\left\|\frac{\theta}{v} - \Theta\right\|_2^2 \\
			&\le \frac{1}{4}\Theta^{-n}\int_{\mathbb{R}} \frac{\theta^\alpha}{v} u_x^2\,\mathrm{d}x + C m^{-2} M^3 \Theta^{1 - \alpha - n}\mathcal{E}(s).
		\end{align*}
		
		Therefore, setting
		\begin{equation*}
			W_n(s) \triangleq \Theta^{-n} H_u(s) + \Theta^{-n - 1 - \beta} J_\theta(s) + L m^{-2} M^3 \Theta^{1 - \alpha - n}\mathcal{E}(s)
		\end{equation*}
		for a sufficiently large constant $L = L(\alpha) > 0$, we have $W_n(s) \ge c M^{-1}\mathcal{A}_n(s)$ and, by \eqref{eq:initbounds}, \eqref{mc:initA}, \eqref{eq:E0-bound}, and $2 - \alpha - n \le 0$,
		\begin{equation*}
			W_n(0) \le C \underline{v}^{-1} K_0^2 + C K_0^2 \underline{v}^{-2} m^{-2} M^3 \le C K_0^2 \underline{v}^{-2} m^{-2} M^3.
		\end{equation*}
		Since $\mathcal{E}(t) \le \mathcal{E}(0)$ by \eqref{eq:basic-id}, integrating \eqref{mc:diff} over $[0, t]$ for any $t \in [0, T]$, using \eqref{eq:basic-est}, taking the supremum over $t \in [0, T]$, and multiplying by $c^{-1} M$ yields
		\begin{equation*}
			Y(T) \le A + B\bigl(1 + Y(T)^2\bigr),
		\end{equation*}
		where
		\begin{equation*}
			A \triangleq C_1 K_0^2 \underline{v}^{-2} m^{-2} M^5, \qquad B \triangleq A\, K_0^2 \underline{v}^{-2} m^{-4} M^4\,\Theta^{-\delta_1},
		\end{equation*}
		and $C_1 \ge 2$ depends only on $\alpha$ and $\beta$.
		
		Under the a priori bound \eqref{mc:barrier} and $\Theta \ge \Theta_1(K_0, \underline{v}, m, M, K_1)$, \eqref{mc:Theta1} gives
		\begin{equation*}
			K_0^2 \underline{v}^{-2} m^{-4} M^4\bigl(1 + K_1^2\bigr)\,\Theta^{-\delta_1} \le 1,
		\end{equation*}
		and hence $B\bigl(1 + K_1^2\bigr) \le A$, so that
		\begin{equation*}
			Y(T) \le A + B\bigl(1 + K_1^2\bigr) \le 2 A = 2 C_1 K_0^2 \underline{v}^{-2} m^{-2} M^5 \triangleq C_2(K_0, \underline{v}, m, M)
		\end{equation*}
		for all $\Theta \ge \Theta_1(K_0, \underline{v}, m, M, K_1)$, which proves \eqref{mc:closedE} and \eqref{mc:unscaledE}.
	\end{proof}
	
	Next, we close the pointwise bounds on $v$ and $\theta$.
	
	\begin{lemma}\label{mc:lem:closure}
		Set $\delta_2 \triangleq \min\left\{\alpha + \beta - 1,\, \frac{1 + \alpha - n}{2}\right\} > 0$. There exists a constant $\bar{C}_1  \ge 1$ \textup{(}independent of $K_1, K_0, \underline{v}, \overline{v}, m, M, T$, and $\Theta$\textup{)} such that, with
		\begin{equation}
			\Theta_2(K_0, \underline{v}, m, M, K_1) \triangleq \max\left\{\Theta_1(K_0, \underline{v}, m, M, K_1),\ \left(8 \bar{C}_1 K_0^4 \underline{v}^{-4} m^{-4} M^8\right)^{1/\delta_2}\right\}, \label{mc:Theta2}
		\end{equation}
		if $\Theta \ge \Theta_2(K_0, \underline{v}, m, M, K_1)$ and the a priori assumptions \eqref{eq:apriori} and \eqref{mc:barrier} hold, then
		\begin{equation}
			\frac{1}{2}\underline{v} \le v(x,t) \le 2\overline{v}, \qquad \frac{3}{4}\Theta \le \theta(x,t) \le \frac{5}{4}\Theta, \qquad (x,t) \in \mathbb{R} \times [0, T]. \label{mc:closed}
		\end{equation}
	\end{lemma}
	
	\begin{proof}
		Assume \eqref{eq:apriori} and \eqref{mc:barrier} hold on $\mathbb{R} \times [0, T]$ with $\Theta \ge \Theta_2$, so that Lemma~\ref{lem:basic-energy}, Lemma~\ref{lem:basic-flux}, and \eqref{mc:unscaledE} are valid on $[0, T]$.
		
		\medskip
		\noindent\textbf{Step 1. Contraction of the temperature bounds.}
		By \eqref{eq:GN} and \eqref{eq:basic-est}, there exists a positive constant $\widetilde{C}$ such that for all $t \in [0, T]$,
		\begin{equation}
			\left\|\frac{\theta(t)}{\Theta} - 1\right\|_\infty^4 \le 4\left\|\frac{\theta(t)}{\Theta} - 1\right\|_2^2 \Theta^{-2}\|\theta_x(t)\|_2^2 \le \widetilde{C} K_0^2 \underline{v}^{-2} M^2 \Theta^{-2}\|\theta_x(t)\|_2^2. \label{mc:tempGN}
		\end{equation}
		Set $\delta_* \triangleq \bigl(8^4 \widetilde{C} K_0^2 \underline{v}^{-2} M^2\bigr)^{-1} > 0$, and define the set
		\begin{equation*}
			\mathcal{B} \triangleq \left\{t \in [0, T] : \Theta^{-2}\|\theta_x(t)\|_2^2 > \delta_*\right\}.
		\end{equation*}
		By Chebyshev's inequality and \eqref{eq:basic-est},
		\begin{equation}
			|\mathcal{B}| \le \delta_*^{-1}\Theta^{-\beta}\int_0^T \Theta^{\beta - 2}\|\theta_x(t)\|_2^2\,\mathrm{d}t \le C K_0^2 \underline{v}^{-2} M^2 \delta_*^{-1}\Theta^{-\beta} = C K_0^4 \underline{v}^{-4} M^4 \Theta^{-\beta}. \label{mc:Bmeas}
		\end{equation}
		For every $t \notin \mathcal{B}$, \eqref{mc:tempGN} yields
		\begin{equation}
			\frac{\|\theta(t) - \Theta\|_\infty}{\Theta} \le \left(\widetilde{C} K_0^2 \underline{v}^{-2} M^2 \delta_*\right)^{1/4} = \frac{1}{8}. \label{mc:goodt}
		\end{equation}
		
		Define
		\begin{equation*}
			\mathcal{O} \triangleq \left\{t \in [0, T] : \|\theta(t) - \Theta\|_\infty > \frac{1}{8}\Theta\right\}.
		\end{equation*}
		Since $\theta - \Theta \in C([0, T]; H^1(\mathbb{R})) \hookrightarrow C([0, T]; L^\infty(\mathbb{R}))$, the set $\mathcal{O}$ is relatively open in $[0, T]$. Moreover, $0 \notin \mathcal{O}$ by \eqref{eq:initbounds}, and $\mathcal{O} \subset \mathcal{B}$ by \eqref{mc:goodt}. For any $t \in [0, T] \setminus \mathcal{O}$, we already have $\|\theta(t) - \Theta\|_\infty \le \frac{1}{8}\Theta < \frac{1}{4}\Theta$.
		
		Fix any $t \in \mathcal{O}$, and set $s \triangleq \sup\bigl([0, t) \setminus \mathcal{O}\bigr)$. Since $0 \notin \mathcal{O}$ and $[0, T] \setminus \mathcal{O}$ is closed, we have $s \in [0, t)$ with $s \notin \mathcal{O}$, so
		\begin{equation*}
			\frac{7}{8}\Theta \le \theta(x, s) \le \frac{9}{8}\Theta \qquad (x \in \mathbb{R}),
		\end{equation*}
		while $(s, t) \subset \mathcal{O} \subset \mathcal{B}$ implies $t - s \le |\mathcal{B}|$. For $\tau \in [s, t]$, define
		\begin{equation*}
			h(\tau) \triangleq \int_s^\tau \left(\left\|\frac{\theta^\alpha}{v} u_x^2(r)\right\|_\infty + \left\|\frac{\theta}{v} u_x(r)\right\|_\infty\right)\mathrm{d}r.
		\end{equation*}
		By \eqref{eq:basic-est}, \eqref{eq:basic-uxinf}, and \eqref{mc:unscaledE}, $h \in W^{1,1}(s, t)$ with $h(s) = 0$ and
		\begin{equation*}
			h'(\tau) = \left\|\frac{\theta^\alpha}{v} u_x^2(\tau)\right\|_\infty + \left\|\frac{\theta}{v} u_x(\tau)\right\|_\infty
		\end{equation*}
		for almost every $\tau \in (s, t)$.
		
		To bound $\theta$ from above, set $w(x, \tau) \triangleq \theta(x, \tau) - \frac{9}{8}\Theta - h(\tau)$ on $\mathbb{R} \times [s, t]$. Since $\theta(\cdot, \tau) - \Theta \in C([s, t]; H^1(\mathbb{R}))$, we have
		\begin{equation*}
			\lim_{|x| \to \infty} w(x, \tau) = -\frac{1}{8}\Theta - h(\tau) \le -\frac{1}{8}\Theta < 0
		\end{equation*}
		uniformly for $\tau \in [s, t]$. Hence $w_+(\cdot, \tau)$ is compactly supported in $\mathbb{R}$ and belongs to $H^1(\mathbb{R})$, with $(w_+)_x = \mathbf{1}_{\{w > 0\}}\theta_x$ and $w_+(\cdot, s) \equiv 0$. By \eqref{eq:theta}, $w$ satisfies
		\begin{equation*}
			w_\tau - \left(\frac{\theta^\beta}{v} w_x\right)_x = \frac{\theta^\alpha}{v} u_x^2 - \frac{\theta}{v} u_x - h'(\tau) \le 0 \qquad \text{in } \mathbb{R} \times (s, t).
		\end{equation*}
		Multiplying this inequality by $w_+ \ge 0$ and integrating by parts over $\mathbb{R}$ gives
		\begin{equation*}
			\frac{1}{2}\frac{\mathrm{d}}{\mathrm{d}\tau}\int_{\mathbb{R}} w_+^2\,\mathrm{d}x + \int_{\{w > 0\}} \frac{\theta^\beta}{v}\theta_x^2\,\mathrm{d}x = \int_{\{w > 0\}} \left(\frac{\theta^\alpha}{v} u_x^2 - \frac{\theta}{v} u_x - h'(\tau)\right) w_+\,\mathrm{d}x \le 0.
		\end{equation*}
		Dropping the nonnegative second term and integrating over $[s, t]$ with $w_+(\cdot, s) \equiv 0$ yields $\|w_+(t)\|_2^2 \le \|w_+(s)\|_2^2 = 0$, hence $w_+(\cdot, t) \equiv 0$, i.e., $\theta(x, t) \le \frac{9}{8}\Theta + h(t)$ for all $x \in \mathbb{R}$. Symmetrically, testing \eqref{eq:theta} by $-\widetilde{w}_+$ for $\widetilde{w}(x, \tau) \triangleq \frac{7}{8}\Theta - h(\tau) - \theta(x, \tau)$ yields $\theta(x, t) \ge \frac{7}{8}\Theta - h(t)$ for all $x \in \mathbb{R}$.
		
		Combining both bounds and using \eqref{eq:apriori}, \eqref{eq:apriori-coeff} together with the pointwise Young inequality $\|u_x\|_\infty \le \frac{1}{2}\Theta^{1 - \alpha} + \frac{1}{2}\Theta^{\alpha - 1}\|u_x\|_\infty^2$, we obtain
		\begin{equation}\label{mc:Zbound}
			\frac{\|\theta(t) - \Theta\|_\infty}{\Theta} \le \frac{1}{8} + \frac{h(t)}{\Theta} \le \frac{1}{8} + C m^{-1}\Theta^{1 - \alpha}(t - s) + C m^{-1}\Theta^{\alpha - 1}\int_s^t \|u_x\|_\infty^2\,\mathrm{d}\tau.
		\end{equation}
		Substituting \eqref{eq:basic-uxinf} into \eqref{mc:Zbound} and applying H\"older's inequality together with \eqref{eq:basic-est}, \eqref{mc:unscaledE}, and \eqref{mc:Bmeas}, we find
		\begin{align*}
			&\frac{\|\theta(t) - \Theta\|_\infty}{\Theta} - \frac{1}{8} \\
			&\quad \le C m^{-1} M^2 \Theta^{1 - \alpha}(t - s) + C m^{-2} M^2 \Theta^{-1}\left(\int_s^t \|u_x\|_2^2\,\mathrm{d}\tau\right)^{1/2}\left(\int_s^t \|u_t\|_2^2\,\mathrm{d}\tau\right)^{1/2}\\
			&\qquad + C K_0 \underline{v}^{-1} m^{-2} M^3 \Theta^{-\alpha}\left(\int_s^t \|u_t\|_2^2\,\mathrm{d}\tau\right)^{1/2}(t - s)^{1/2}\\
			&\quad \le C K_0^4 \underline{v}^{-4} m^{-1} M^6 \Theta^{1 - \alpha - \beta} + C K_0^2 \underline{v}^{-2} m^{-3} M^{11/2}\Theta^{\frac{n - \alpha - 1}{2}} \\
			&\qquad + C K_0^4 \underline{v}^{-4} m^{-3} M^{15/2}\Theta^{\frac{n - 2\alpha - \beta}{2}}.
		\end{align*}
		Since $\alpha > \frac{1}{2}$ and $\alpha + \beta > 1$, we have
		\begin{equation*}
			\max\left\{1 - \alpha - \beta,\ \frac{n - \alpha - 1}{2},\ \frac{n - 2\alpha - \beta}{2}\right\} = \max\left\{1 - \alpha - \beta,\ \frac{n - \alpha - 1}{2}\right\} = -\delta_2 < 0.
		\end{equation*}
		Consequently, for a constant $\bar{C}_1 = \bar{C}_1(\alpha, \beta) \ge 1$ and every $t \in [0, T]$,
		\begin{equation}
			\frac{\|\theta(t) - \Theta\|_\infty}{\Theta} \le \frac{1}{8} + \bar{C}_1 K_0^4 \underline{v}^{-4} m^{-3} M^8 \Theta^{-\delta_2}. \label{mc:temp_raw}
		\end{equation}
		Since $0 < m < 1$, for all $\Theta \ge \Theta_2(K_0, \underline{v}, m, M, K_1)$ defined in \eqref{mc:Theta2}, we have $$\bar{C}_1 K_0^4 \underline{v}^{-4} m^{-3} M^8 \Theta^{-\delta_2} \le \bar{C}_1 K_0^4 \underline{v}^{-4} m^{-4} M^8 \Theta_2^{-\delta_2} \le \frac{1}{8},$$ and hence
		\begin{equation}
			\frac{\|\theta(t) - \Theta\|_\infty}{\Theta} \le \frac{1}{4}, \qquad \text{i.e.,} \qquad \frac{3}{4}\Theta \le \theta(x, t) \le \frac{5}{4}\Theta, \qquad (x, t) \in \mathbb{R} \times [0, T]. \label{mc:temp_tight}
		\end{equation}
		
		\medskip
		\noindent\textbf{Step 2. Contraction of the specific-volume bounds.}
		By virtue of $u_x = v_t$, \eqref{eq:fluxdef} can be rewritten as follows:
		\begin{equation}
			v_t + \left(\frac{\Theta}{\theta^\alpha} - g\right) v = \theta^{1 - \alpha}, \qquad g \triangleq \frac{F}{\theta^\alpha}. \label{mc:vode}
		\end{equation}
		Solving \eqref{mc:vode} on $[0, t]$ yields
		\begin{equation}
			v(x, t) = \Lambda(x, 0, t)\, v_0(x) + \int_0^t \Lambda(x, s, t)\,\theta^{1 - \alpha}(x, s)\,\mathrm{d}s, \label{mc:vrep}
		\end{equation}
		where
		\begin{equation*}
			\Lambda(x, s, t) \triangleq \exp\left\{-\int_s^t \left(\frac{\Theta}{\theta^\alpha(x, r)} - g(x, r)\right)\mathrm{d}r\right\}, \qquad 0 \le s \le t \le T.
		\end{equation*}
		
		By virtue of \eqref{eq:apriori-coeff} and \eqref{eq:basic-Finf}, we have
		\begin{equation*}
			|g(x, r)| \le C m^{-1/2}\Theta^{-\frac{\alpha}{2}}\|u_x\|_2^{1/2}\|u_t\|_2^{1/2} + C K_0^{1/2} \underline{v}^{-1/2} m^{-1/2} M^{1/2}\Theta^{\frac{1}{2} - \alpha}\|u_t\|_2^{1/2}.
		\end{equation*}
		For any $0 \le s \le t \le T$, H\"older's inequality, \eqref{eq:basic-est}, \eqref{mc:unscaledE}, and Young's inequality give, for every $\varepsilon > 0$,
		{ \small \begin{align}
			\int_s^t |g(x, r)|\,\mathrm{d}r
			&\le C K_0^{1/2} \underline{v}^{-1/2} m^{-1/2} M^{1/2} C_2^{1/4}\left(\Theta^{\frac{1 - 3\alpha + n}{4}} (t - s)^{1/2} + \Theta^{\frac{2 - 4\alpha + n}{4}} (t - s)^{3/4}\right) \nonumber\\
			&\le \varepsilon\Theta^{1 - \alpha}(t - s) + C_\varepsilon\left(K_0 \underline{v}^{-1} m^{-1} M C_2^{1/2}\Theta^{\frac{n - \alpha - 1}{2}} + K_0^2 \underline{v}^{-2} m^{-2} M^2 C_2 \Theta^{n - \alpha - 1}\right). \label{mc:gint}
		\end{align}}
		Since $\frac{3}{4}\Theta \le \theta(x, r) \le \frac{5}{4}\Theta$ by \eqref{mc:temp_tight}, we have $\frac{\Theta}{\theta^\alpha(x, r)} \ge (\frac{4}{5})^\alpha\Theta^{1 - \alpha}$. Choosing $\varepsilon \triangleq \frac{1}{8}(\frac{4}{5})^\alpha$ in \eqref{mc:gint} and using $K_0, \underline{v}^{-1}, m^{-1}, M, C_2 \ge 1$ and $\Theta \ge 2$ with $\frac{n - \alpha - 1}{2} \le -\delta_2 < 0$, we obtain
		\begin{equation*}
			\left|\int_s^t g(x, r)\,\mathrm{d}r\right| \le \frac{1}{8}\int_s^t \frac{\Theta}{\theta^\alpha(x, r)}\,\mathrm{d}r + \xi_\Theta,
		\end{equation*}
		where, substituting $C_2 = 2 C_1 K_0^2 \underline{v}^{-2} m^{-2} M^5$ and taking $\bar{C}_1 = \bar{C}_1(\alpha, \beta) \ge 1$ to control both \eqref{mc:temp_raw} and this bound,
		\begin{equation*}
			\xi_\Theta \triangleq C K_0^2 \underline{v}^{-2} m^{-2} M^2 C_2 \Theta^{-\delta_2} \le \bar{C}_1 K_0^4 \underline{v}^{-4} m^{-4} M^7 \Theta^{-\delta_2}.
		\end{equation*}
		Consequently, for all $0 \le s \le t \le T$,
		\begin{equation*}
			e^{-\xi_\Theta}\exp\left\{-\frac{9}{8}\int_s^t \frac{\Theta}{\theta^\alpha(x, r)}\,\mathrm{d}r\right\}
			\le \Lambda(x, s, t)
			\le e^{\xi_\Theta}\exp\left\{-\frac{7}{8}\int_s^t \frac{\Theta}{\theta^\alpha(x, r)}\,\mathrm{d}r\right\}.
		\end{equation*}
		
		Substituting these bounds together with $\frac{3}{4}\frac{\Theta}{\theta^\alpha} \le \theta^{1 - \alpha} \le \frac{5}{4}\frac{\Theta}{\theta^\alpha}$ into \eqref{mc:vrep} and using the elementary identity
		\begin{equation*}
			\int_0^t \frac{\Theta}{\theta^\alpha(x, s)}\exp\left\{-\lambda\int_s^t \frac{\Theta}{\theta^\alpha(x, r)}\,\mathrm{d}r\right\}\mathrm{d}s = \frac{1}{\lambda}\bigl(1 - \phi_\lambda(x, t)\bigr) \qquad (\lambda > 0),
		\end{equation*}
		where $\phi_\lambda(x, t) \triangleq \exp\left\{-\lambda\int_0^t \frac{\Theta}{\theta^\alpha(x, r)}\,\mathrm{d}r\right\} \in (0, 1]$, we obtain for $\lambda = \frac{7}{8}$ and $\lambda = \frac{9}{8}$, respectively,
		\begin{align*}
			v(x, t) &\le e^{\xi_\Theta}\left[\phi_{7/8}(x, t)\, v_0(x) + \frac{5}{4}\cdot\frac{8}{7}\bigl(1 - \phi_{7/8}(x, t)\bigr)\right] \le e^{\xi_\Theta}\max\left\{v_0(x),\, \frac{10}{7}\right\} \le \frac{10}{7}e^{\xi_\Theta}\overline{v},\\
			v(x, t) &\ge e^{-\xi_\Theta}\left[\phi_{9/8}(x, t)\, v_0(x) + \frac{3}{4}\cdot\frac{8}{9}\bigl(1 - \phi_{9/8}(x, t)\bigr)\right] \ge e^{-\xi_\Theta}\min\left\{v_0(x),\, \frac{2}{3}\right\} \ge \frac{2}{3}e^{-\xi_\Theta}\underline{v},
		\end{align*}
		where we used $\underline{v} \le v_0(x) \le \overline{v}$ and $\underline{v} \le 1 \le \overline{v}$. Using $M > 1$ and \eqref{mc:Theta2}, we directly obtain for all $\Theta \ge \Theta_2(K_0, \underline{v}, m, M, K_1)$ that
		\begin{equation*}
			\xi_\Theta \le \bar{C}_1 K_0^4 \underline{v}^{-4} m^{-4} M^8 \Theta_2^{-\delta_2} \le \frac{1}{8} < \log\frac{4}{3}.
		\end{equation*}
		Since $\frac{4}{3}\cdot\frac{10}{7} = \frac{40}{21} < 2$ and $\frac{3}{4}\cdot\frac{2}{3} = \frac{1}{2}$, it follows that
		\begin{equation*}
			\frac{1}{2}\underline{v} \le v(x, t) \le 2\overline{v}, \qquad (x, t) \in \mathbb{R} \times [0, T].
		\end{equation*}
		
		Combining this with \eqref{mc:temp_tight} establishes \eqref{mc:closed} on $\mathbb{R} \times [0, T]$.
	\end{proof}
	
	We now recover the $L^2$ estimate for $v_x$ together with the second-order dissipation for $u$ and $\theta$.
	
	\begin{lemma}\label{mc:lem:vx}
		Under the assumptions of Lemma~\ref{mc:lem:closure}, there exists a positive constant $\mathcal{M}(\Theta)$, independent of $T$, such that
		\begin{equation}
		\|v_x(t)\|_2^2 + \int_0^T \left(\|v_x\|_2^2 + \|u_{xx}\|_2^2 + \|\theta_{xx}\|_2^2\right)\mathrm{d}t \le \mathcal{M}(\Theta). \label{mc:vx_est}
		\end{equation}
	\end{lemma}
	
	\begin{proof}

		Throughout this proof, $M_\Theta$ denotes a generic
		positive constant depending only on
		$\alpha,\beta,K_0,\underline v,\overline v,m,M$
		and $\Theta$, but independent of $T$.
		Its value may vary from line to line.
		By Lemmas~\ref{lem:basic-energy}, \ref{mc:lem:energy}, and~\ref{mc:lem:closure}, both \eqref{mc:closed} and the unweighted bound
		\begin{equation}
			\left(\|u_x(t)\|_2^2 + \|\theta_x(t)\|_2^2\right) + \int_0^T \left(\|u_x\|_2^2 + \|\theta_x\|_2^2 + \|u_t\|_2^2 + \|\theta_t\|_2^2\right)\mathrm{d}t \le M_\Theta \label{mc:H1}
		\end{equation}
		hold on $[0, T]$.
		
		\medskip
		\noindent\textbf{Step 1. Estimate for $v_x$.}
		Set $z \triangleq (\log v)_x = v_x / v$. By \eqref{eq:v}, we have $(\log v)_t = u_x / v$ and hence $z_t = (u_x / v)_x$. Expanding the pressure and viscous terms in \eqref{eq:u} yields
		\begin{equation*}
			u_t + \frac{\theta_x}{v} - \frac{\theta}{v} z = \bigl(\theta^\alpha (\log v)_t\bigr)_x = \theta^\alpha z_t + \alpha\theta^{\alpha - 1}\theta_x\frac{u_x}{v}.
		\end{equation*}
		Thus,
		\begin{equation*}
			z_t + \frac{\theta^{1 - \alpha}}{v} z = \theta^{-\alpha} u_t + \frac{\theta^{-\alpha}\theta_x}{v} - \alpha\frac{\theta_x u_x}{\theta v}.
		\end{equation*}
		Multiplying the preceding identity by $z$, integrating over $\mathbb{R}$, and applying \eqref{mc:closed} together with Cauchy--Schwarz and Young's inequalities yields
		\begin{equation}
			\frac{\mathrm{d}}{\mathrm{d}t}\|z\|_2^2 + \int_{\mathbb{R}} \frac{\theta^{1 - \alpha}}{v} z^2\,\mathrm{d}x \le M_\Theta\left(\|u_t\|_2^2 + \|\theta_x\|_2^2 + \|\theta_x\|_2^2\|u_x\|_\infty^2\right). \label{mc:z_ode}
		\end{equation}
		Thanks to \eqref{eq:GN}, \eqref{eq:fluxdef}, \eqref{eq:basic-id}, \eqref{eq:E0-bound},  \eqref{mc:closed}, and \eqref{mc:H1}, we have
		\begin{equation*}
			\|u_x\|_\infty^2 \le M_\Theta\left(1 + \|F\|_\infty^2\right) \le M_\Theta\left(1 + \|u_x\|_2\|u_t\|_2 + \|u_t\|_2\right) \le M_\Theta\left(1 + \|u_t\|_2\right).
		\end{equation*}
		Using Young's inequality and $\sup \limits_{0 \le t \le T}\|\theta_x(t)\|_2^2 \le M_\Theta$ from \eqref{mc:H1}, we estimate the last term of \eqref{mc:z_ode} as
		\begin{align*}
			\|\theta_x\|_2^2\|u_x\|_\infty^2 
			\le M_\Theta\left(\|\theta_x\|_2^2 + \|\theta_x\|_2^4 + \|u_t\|_2^2\right) \le M_\Theta\left(\|\theta_x\|_2^2 + \|u_t\|_2^2\right).
		\end{align*}
	Substituting this bound into \eqref{mc:z_ode},
	integrating with respect to time, and using
	\eqref{eq:init-cond}, \eqref{mc:closed}, and
	\eqref{mc:H1}, we obtain, for any $t\in[0,T]$,
	\begin{equation*}
		\|z(t)\|_2^2
		+ \int_0^T \|z(s)\|_2^2\,\mathrm{d}s
		\le M_\Theta.
	\end{equation*}
	Since $|v_x|=v|z|\le 2\overline{v}|z|$
	by \eqref{mc:closed}, it follows that
	\begin{equation}
		\|v_x(t)\|_2^2
		+ \int_0^T \|v_x(s)\|_2^2\,\mathrm{d}s
		\le M_\Theta.
		\label{mc:vx_only}
	\end{equation}
		
		\medskip
		\noindent\textbf{Step 2. Second-order dissipation for $u$ and $\theta$.}
		Expanding the momentum and temperature equations \eqref{eq:u} and \eqref{eq:theta} yields
		\begin{align*}
			u_{xx} &= \frac{v}{\theta^\alpha}\left(u_t + \frac{\theta_x}{v} - \frac{\theta v_x}{v^2}\right) - \frac{\alpha}{\theta}\theta_x u_x + \frac{v_x}{v} u_x,\\
			\theta_{xx} &= \frac{v}{\theta^\beta}\left(\theta_t + \frac{\theta}{v} u_x - \frac{\theta^\alpha}{v} u_x^2\right) - \frac{\beta}{\theta}\theta_x^2 + \frac{v_x}{v}\theta_x.
		\end{align*}
		By \eqref{mc:closed}, \eqref{mc:H1}, \eqref{mc:vx_only}, \eqref{eq:GN} \textup{(}which gives $\|f\|_\infty^2 \le 2\|f\|_2\|f_x\|_2$\textup{)}, and Young's inequality, we have
		\begin{align*}
			\|u_{xx}\|_2^2 &\le M_\Theta\left(\|u_t\|_2^2 + \|\theta_x\|_2^2 + \|v_x\|_2^2\right) + M_\Theta\left(\|\theta_x\|_2^2 + \|v_x\|_2^2\right)\|u_x\|_\infty^2\\
			&\le M_\Theta\left(\|u_t\|_2^2 + \|\theta_x\|_2^2 + \|v_x\|_2^2\right) + M_\Theta\|u_x\|_2\|u_{xx}\|_2\\
			&\le \frac{1}{2}\|u_{xx}\|_2^2 + M_\Theta\left(\|u_t\|_2^2 + \|u_x\|_2^2 + \|\theta_x\|_2^2 + \|v_x\|_2^2\right).
		\end{align*}
		Absorbing $\frac{1}{2}\|u_{xx}\|_2^2$ into the left-hand side and integrating over $[0, T]$ via \eqref{mc:H1} and \eqref{mc:vx_only} gives $\int_0^T \|u_{xx}\|_2^2\,\mathrm{d}t \le M_\Theta$. Similarly,
		\begin{align*}
			\|\theta_{xx}\|_2^2 &\le M_\Theta\left(\|\theta_t\|_2^2 + \|u_x\|_2^2\right) + M_\Theta\|u_x\|_2^2\|u_x\|_\infty^2 + M_\Theta\left(\|\theta_x\|_2^2 + \|v_x\|_2^2\right)\|\theta_x\|_\infty^2\\
			&\le M_\Theta\left(\|\theta_t\|_2^2 + \|u_x\|_2^2\right) + M_\Theta\|u_x\|_2\|u_{xx}\|_2 + M_\Theta\|\theta_x\|_2\|\theta_{xx}\|_2\\
			&\le \frac{1}{2}\|\theta_{xx}\|_2^2 + M_\Theta\left(\|\theta_t\|_2^2 + \|u_x\|_2^2 + \|\theta_x\|_2^2 + \|u_{xx}\|_2^2\right).
		\end{align*}
		Absorbing $\frac{1}{2}\|\theta_{xx}\|_2^2$ and integrating over $[0, T]$ yields $\int_0^T \|\theta_{xx}\|_2^2\,\mathrm{d}t \le M_\Theta$. Combining this with \eqref{mc:vx_only} proves \eqref{mc:vx_est}.
	\end{proof}
	
	Combining Lemmas~\ref{lem:basic-energy} and \ref{mc:lem:energy}--\ref{mc:lem:vx}, we summarize the complete uniform-in-time a priori estimate for the case $0 \le \beta \le n + 1$.
	
	\begin{proposition}\label{mc:prop:main}
		Fix $m = \frac{1}{4}\underline{v}$, $M = 4\overline{v}$, and set
		\begin{align*}
			K_1 &\triangleq 2 C_2(K_0, \underline{v}, m, M) = 4^8 C_1 K_0^2 \underline{v}^{-4} \overline{v}^5,\\
			\Theta_2 &\triangleq \max\Biggl\{2,\ 8 C_S K_0,\ \left(4^8 K_0^2 \underline{v}^{-6} \overline{v}^4 \left(1 + 4^{16} C_1^2 K_0^4 \underline{v}^{-8} \overline{v}^{10}\right)\right)^{1/\delta_1}, \left(2^{27} \bar{C}_1 K_0^4 \underline{v}^{-8} \overline{v}^8\right)^{1/\delta_2}\Biggr\},
		\end{align*}
		where $C_1, \bar{C}_1, \delta_1, \delta_2$ are the constants from Lemmas~\ref{mc:lem:energy} and~\ref{mc:lem:closure}.
		If $\Theta \ge \Theta_2$ and the a priori assumptions \eqref{eq:apriori} and \eqref{mc:barrier} hold, then $Y(T) \le C_2(K_0, \underline{v}, m, M) < K_1$,
		\begin{equation}
			\frac{1}{2}\underline{v} \le v(x,t) \le 2\overline{v}, \qquad \frac{3}{4}\Theta \le \theta(x,t) \le \frac{5}{4}\Theta, \qquad (x,t) \in \mathbb{R} \times [0, T], \label{mc:prop_closed}
		\end{equation}
		and
		\begin{equation}
			 \|(v - 1, u, \theta - \Theta)(t)\|_{H^1}^2 + \int_0^T \left(\|v_x\|_2^2 + \|(u_x, \theta_x)\|_{H^1}^2 + \|(u_t, \theta_t)\|_2^2\right)\mathrm{d}t \le \mathcal{M}(\Theta), \label{mc:full_H1}
		\end{equation}
		where $\mathcal{M}(\Theta) > 0$ is independent of $T$.
	\end{proposition}
	
	\begin{proof}
		At $m = \frac{1}{4}\underline{v}$, $M = 4\overline{v}$, and $K_1 = 4^8 C_1 K_0^2 \underline{v}^{-4} \overline{v}^5$, the threshold $\Theta_2$ above coincides with $\Theta_2(K_0, \underline{v}, m, M, K_1)$ in \eqref{mc:Theta2}, and in particular $\Theta \ge \Theta_2 \ge \Theta_1(K_0, \underline{v}, m, M, K_1)$. Hence Lemma~\ref{mc:lem:energy} yields $Y(T) \le C_2(K_0, \underline{v}, m, M) < K_1$ and \eqref{mc:unscaledE}, Lemma~\ref{mc:lem:closure} yields \eqref{mc:prop_closed} on $\mathbb{R} \times [0, T]$, and Lemma~\ref{mc:lem:vx} yields \eqref{mc:vx_est}. Combining \eqref{eq:basic-est}, \eqref{mc:unscaledE}, and \eqref{mc:vx_est} establishes \eqref{mc:full_H1}.
	\end{proof}

	\subsection{The case \texorpdfstring{$\beta > n + 1$}{beta > n + 1}}\label{sec:high_beta}
	
	We now turn to the parameter range
	\begin{equation}
		\alpha > \frac{1}{2}, \qquad n = \max\{\alpha, 2 - \alpha\}, \qquad \beta > n + 1. \label{hc:range}
	\end{equation}
	Note that \eqref{hc:range} implies $\alpha + \beta > 2$. In contrast to Subsection~\ref{sec:moderate_beta}, since $\beta > n + 1$, the initial thermal term $\Theta^{\beta - 1 - n}\|\theta_{0x}\|_2^2$ in $\mathcal{A}_n(0)$ (cf.~\eqref{mc:An}--\eqref{mc:initA}) is no longer uniformly bounded in $\Theta$ under \eqref{eq:init-cond} alone. To overcome this difficulty, we introduce a shifted Lipschitz time weight and combine the weighted first-order energy estimates with a time-derivative estimate.
	
	Set
	\begin{equation}
		\ell \triangleq (1 - \alpha)_+ = \max\{1 - \alpha,\, 0\},  \label{hc:elldelta}
	\end{equation}
	so that $n = \alpha + 2\ell \ge 1$, and define the shifted Lipschitz time weight
	\begin{equation}
		t_* \triangleq \Theta^{-\ell}, \qquad \tau \triangleq \Theta^{1 - \beta}, \qquad \sigma(t) \triangleq \min\{t_*,\, t + \tau\}. \label{hc:weight}
	\end{equation}
	Since $\beta - 1 > n = \alpha + 2\ell > \ell$, we have $\tau < t_*$ whenever $\Theta \ge 2$. In particular, $\sigma(0) = \tau > 0$, $\sigma'(t) = \mathbf{1}_{(0, t_* - \tau)}(t)$ almost everywhere, and
	\begin{equation}
		\tau \le \sigma(t) \le t_*, \qquad \sigma(t)^{-1}\Theta^{-\beta} \le \Theta^{-1}, \qquad \sigma(t)\Theta^{1 - \alpha} \le \Theta^{1 - \alpha - \ell} \le 1. \label{hc:weightrel}
	\end{equation}
	Define the weighted energy and dissipation functionals
	\begin{align}
		\mathcal{A}(t) &\triangleq \sigma\Theta^{\alpha - 1}\|u_x(t)\|_2^2 + \sigma\Theta^{\beta - 2}\|\theta_x(t)\|_2^2 + \sigma^2\Theta^{-1}\|u_t(t)\|_2^2 + \sigma^2\Theta^{-2}\|\theta_t(t)\|_2^2, \label{hc:A}\\
		\mathcal{D}_1(t) &\triangleq \sigma\left(\Theta^{-1}\|u_t(t)\|_2^2 + \Theta^{-2}\|\theta_t(t)\|_2^2\right), \label{hc:D1}\\
		\mathcal{D}_2(t) &\triangleq \sigma^2\left(\Theta^{\alpha - 1}\|u_{xt}(t)\|_2^2 + \Theta^{\beta - 2}\|\theta_{xt}(t)\|_2^2\right), \label{hc:D2}
	\end{align}
	and set
	\begin{equation}
		\widetilde{Y}(t) \triangleq \sup_{0 \le s \le t}\mathcal{A}(s) + \int_0^t \mathcal{D}_1(s)\,\mathrm{d}s, \qquad t \in [0, T]. \label{hc:Ydef}
	\end{equation}
	
	We first show that the weighted initial energy $\mathcal{A}(0)$ is bounded uniformly in $\Theta$.
	
	\begin{lemma}\label{hc:lem:initial}
		Under the assumptions of Theorem~\ref{thm:main}, there exists a constant $C_3 > 0$, depending only on $\alpha$ and $\beta$, such that
		\begin{equation}
			\mathcal{A}(0) \le C_3 K_0^4 \underline{v}^{-4}. \label{hc:initialA}
		\end{equation}
	\end{lemma}
	
	\begin{proof}
		Evaluating \eqref{eq:u} and \eqref{eq:theta} at $t = 0$ gives
		\begin{align*}
			u_t(0) &= \frac{\theta_0^\alpha}{v_0} u_{0xx} + \frac{\alpha\theta_0^{\alpha - 1}}{v_0}\theta_{0x} u_{0x} - \frac{\theta_0^\alpha}{v_0^2} v_{0x} u_{0x} - \frac{\theta_{0x}}{v_0} + \frac{\theta_0}{v_0^2} v_{0x},\\
			\theta_t(0) &= \frac{\theta_0^\beta}{v_0}\theta_{0xx} + \frac{\beta\theta_0^{\beta - 1}}{v_0}\theta_{0x}^2 - \frac{\theta_0^\beta}{v_0^2} v_{0x}\theta_{0x} + \frac{\theta_0^\alpha}{v_0} u_{0x}^2 - \frac{\theta_0}{v_0} u_{0x}.
		\end{align*}
		It follows from \eqref{eq:init-cond}, \eqref{eq:initbounds}, $K_0 \ge 1$, $0 < \underline{v} \le 1$, $\Theta \ge 2$, and the Sobolev embedding $H^1(\mathbb{R}) \hookrightarrow L^\infty(\mathbb{R})$ that
		\begin{equation*}
			\|u_t(0)\|_2 \le C K_0^2 \underline{v}^{-2} \Theta^{\max\{\alpha, 1\}}, \qquad \|\theta_t(0)\|_2 \le C K_0^2 \underline{v}^{-2} \Theta^\beta.
		\end{equation*}
		Substituting $\sigma(0) = \Theta^{1 - \beta}$ into \eqref{hc:A} yields
		\begin{equation*}
			\mathcal{A}(0) \le C K_0^2\left(\Theta^{\alpha - \beta} + \Theta^{-1}\right) + C K_0^4 \underline{v}^{-4}\left(\Theta^{1 + 2\max\{\alpha, 1\} - 2\beta} + 1\right).
		\end{equation*}
		Since $n = \max\{\alpha, 2 - \alpha\} \ge \max\{\alpha, 1\}$ for $\alpha > \frac{1}{2}$, the hypothesis $\beta > n + 1$ ensures $\alpha - \beta < -1$ and $1 + 2\max\{\alpha, 1\} - 2\beta < -1$. Hence \eqref{hc:initialA} holds.
	\end{proof}
	
	Fix a constant $K_2 \ge 1$ and assume the a priori assumption
	\begin{equation}
		\widetilde{Y}(T) \le K_2. \label{hc:barrier_assump}
	\end{equation}
	Combining Lemma~\ref{hc:lem:initial} with the weighted first-order and time-derivative estimates, we now establish the weighted energy bound for $\widetilde{Y}(T)$.
	
	\begin{lemma}\label{hc:lem:energy}
		Set $\delta_3 \triangleq \frac{1}{4}\min\{2\alpha - 1,\, 1\} > 0$. 
		There exist constants $C_4 \ge \max\{C_3, 1\}$ and $\bar{C}_2 \ge 2$, depending only on $\alpha$ and $\beta$ \textup{(}independent of $K_2, K_0, \underline{v}, \overline{v}, m, M, T$, and $\Theta$\textup{)}, such that with
		\begin{equation}
			\Theta_3(K_0, \underline{v}, m, M, K_2) \triangleq \max\left\{2,\ 8 C_S K_0,\ \left(\bar{C}_2 K_0 \underline{v}^{-1} m^{-2} M^3 (1 + K_2)\right)^{1/\delta_3}\right\}, \label{hc:Theta3}
		\end{equation}
		if $\Theta \ge \Theta_3(K_0, \underline{v}, m, M, K_2)$ and \eqref{eq:apriori}, \eqref{hc:barrier_assump} hold, then
		\begin{equation}
			\widetilde{Y}(T) \le C_4 K_0^4 \underline{v}^{-4} m^{-4} M^5 \triangleq C_5(K_0, \underline{v}, m, M). \label{hc:strict_Y}
		\end{equation}
	\end{lemma}
	
	\begin{proof}
		Assume \eqref{eq:apriori} and \eqref{hc:barrier_assump} hold on $\mathbb{R} \times [0, T]$ with $\Theta \ge \Theta_3(K_0, \underline{v}, m, M, K_2)$. On $[0, T]$, \eqref{hc:barrier_assump} directly gives
		\begin{gather}
			\|u_x(s)\|_2^2 \le K_2 \sigma^{-1}\Theta^{1 - \alpha}, \qquad \|\theta_x(s)\|_2^2 \le K_2 \sigma^{-1}\Theta^{2 - \beta}, \label{hc:gradboot}\\
			\|u_t(s)\|_2^2 \le K_2 \sigma^{-2}\Theta, \qquad \|\theta_t(s)\|_2^2 \le K_2 \sigma^{-2}\Theta^2. \label{hc:timeboot}
		\end{gather}
		Multiplying \eqref{eq:basic-uxinf} by $\sigma$ and substituting \eqref{hc:gradboot}--\eqref{hc:timeboot} and \eqref{hc:weightrel}, we obtain for all $s \in [0, T]$,
		\begin{align*}
			\sigma\|u_x\|_\infty &\le C M \sigma\Theta^{1 - \alpha} + C m^{-1/2} M K_2^{1/2}\sigma^{1/4}\Theta^{\frac{2 - 3\alpha}{4}} + C K_0^{1/2} \underline{v}^{-1/2} m^{-1/2} M^{3/2} K_2^{1/4}\sigma^{1/2}\Theta^{\frac{3 - 4\alpha}{4}}\\
			&\le C M + C M\left(m^{-1/2} K_2^{1/2} + K_0^{1/2} \underline{v}^{-1/2} m^{-1/2} M^{1/2} K_2^{1/4}\right)\Theta^{-\delta_3},
		\end{align*}
		where we used $\frac{2 - 3\alpha - \ell}{4} \le -\delta_3$ and $\frac{3 - 4\alpha - 2\ell}{4} \le -\delta_3$ for every $\alpha > \frac{1}{2}$. By \eqref{hc:Theta3} and $\bar{C}_2 \ge 2$ together with $K_0, \underline{v}^{-1}, m^{-1}, M, K_2 \ge 1$, we have
		\begin{equation*}
			\left(m^{-1/2} K_2^{1/2} + K_0^{1/2} \underline{v}^{-1/2} m^{-1/2} M^{1/2} K_2^{1/4}\right)\Theta^{-\delta_3} \le 2 K_0 \underline{v}^{-1} m^{-2} M^3 (1 + K_2)\Theta_3^{-\delta_3} \le \frac{2}{\bar{C}_2} \le 1,
		\end{equation*}
		and hence
		\begin{equation}
			\sigma(s)\|u_x(s)\|_\infty \le C M, \qquad s \in [0, T]. \label{hc:baseline}
		\end{equation}
		
		\medskip
		\noindent\textbf{Step 1. Weighted first-order energy estimate.}
		Set $H_u(s) \triangleq \frac{1}{2}\int_{\mathbb{R}} \frac{\theta^\alpha}{v} u_x^2\,\mathrm{d}x - \int_{\mathbb{R}}(\frac{\theta}{v} - \Theta)u_x\,\mathrm{d}x$ and $H_\theta(s) \triangleq \frac{1}{2}\int_{\mathbb{R}} \frac{\theta^\beta}{v}\theta_x^2\,\mathrm{d}x$. Multiplying \eqref{eq:theta} by $\theta_t$ and integrating by parts over $\mathbb{R}$ gives
		\begin{equation}
			H_\theta'(s) + \|\theta_t\|_2^2 = \int_{\mathbb{R}} \left(\frac{\theta^\alpha}{v} u_x^2 - \frac{\theta}{v} u_x\right)\theta_t\,\mathrm{d}x + \frac{\beta}{2}\int_{\mathbb{R}} \frac{\theta^{\beta - 1}\theta_t}{v}\theta_x^2\,\mathrm{d}x - \frac{1}{2}\int_{\mathbb{R}} \frac{\theta^\beta}{v^2} u_x\theta_x^2\,\mathrm{d}x. \label{hc:Htheta_id}
		\end{equation}
		Multiplying \eqref{mc:Hu_id} by $\sigma\Theta^{-1}$ and \eqref{hc:Htheta_id} by $\sigma\Theta^{-2}$, adding the two identities, and using \eqref{eq:apriori}--\eqref{eq:apriori-coeff}, we obtain
		\begin{align}
			&\frac{\mathrm{d}}{\mathrm{d}s}\left(\sigma\Theta^{-1} H_u + \sigma\Theta^{-2} H_\theta\right) + \mathcal{D}_1 \nonumber\\
			&\quad \le \sigma'\Theta^{-1}|H_u| + \sigma'\Theta^{-2} H_\theta + C\Bigl\{m^{-1}\sigma\Theta^{-1}\|u_x\|_2\|\theta_t\|_2 + m^{-2}\sigma\|u_x\|_2^2 \nonumber\\
			&\qquad + m^{-2}\sigma\Theta^{\alpha - 1}\|u_x\|_\infty\|u_x\|_2^2 + m^{-2}\sigma\Theta^{\beta - 2}\|u_x\|_\infty\|\theta_x\|_2^2 \nonumber\\
			&\qquad + m^{-1}\sigma\Theta^{\alpha - 2}\|\theta_t\|_\infty\|u_x\|_2^2 + m^{-1}\sigma\Theta^{\beta - 3}\|\theta_t\|_\infty\|\theta_x\|_2^2\Bigr\}. \label{hc:first_raw}
		\end{align}
		
		By Young's inequality, \eqref{eq:basic-presL2}, and $0 \le \sigma' \le \mathbf{1}_{[0, t_*]}$,
		\begin{equation*}
			\sigma'\Theta^{-1}|H_u| + \sigma'\Theta^{-2} H_\theta \le C m^{-1} D_0 + C\mathbf{1}_{[0, t_*]} m^{-2} M^3\Theta^{-\alpha}\mathcal{E}.
		\end{equation*}
		Next, it follows from \eqref{hc:weightrel}, \eqref{hc:baseline}, and Young's inequality that
		\begin{equation*}
			C m^{-1}\sigma\Theta^{-1}\|u_x\|_2\|\theta_t\|_2 + C m^{-2}\sigma\|u_x\|_2^2 + C m^{-2}(\sigma\|u_x\|_\infty) D_0 \le \frac{1}{6}\mathcal{D}_1 + C m^{-2} M D_0.
		\end{equation*}
		For the last two terms in \eqref{hc:first_raw}, using $\|\theta_t\|_\infty \le \sqrt{2}\|\theta_t\|_2^{1/2}\|\theta_{xt}\|_2^{1/2}$ from \eqref{eq:GN}, Young's inequality, \eqref{hc:weightrel}, and \eqref{hc:gradboot}, we estimate
		\begin{align*}
			C m^{-1}\sigma\Theta^{\alpha - 2}\|\theta_t\|_\infty\|u_x\|_2^2
			&\le C\left(\sigma^{1/4}\Theta^{-1/2}\|\theta_t\|_2^{1/2}\right)\left(\varepsilon_1^{1/4}\sigma^{1/2}\Theta^{\frac{\beta - 2}{4}}\|\theta_{xt}\|_2^{1/2}\right) \\
			&\quad \times \left(\varepsilon_1^{-1/4} m^{-1}\sigma^{1/4}\Theta^{\alpha - 1 - \frac{\beta}{4}}\|u_x\|_2^2\right)\\
			&\le \frac{1}{6}\mathcal{D}_1 + \varepsilon_1\mathcal{D}_2 + C\varepsilon_1^{-1/2} m^{-2}\sigma^{1/2}\Theta^{2\alpha - 2 - \frac{\beta}{2}}\|u_x\|_2^4\\
			&\le \frac{1}{6}\mathcal{D}_1 + \varepsilon_1\mathcal{D}_2 + C\varepsilon_1^{-1/2} m^{-2} K_2\Theta^{-1/2} D_0,
		\end{align*}
		where we used $\sigma^{1/2}\Theta^{\alpha - 1 - \beta/2}\|u_x\|_2^2 \le K_2(\sigma^{-1}\Theta^{-\beta})^{1/2} \le K_2\Theta^{-1/2}$. Similarly,
		\begin{align*}
			C m^{-1}\sigma\Theta^{\beta - 3}\|\theta_t\|_\infty\|\theta_x\|_2^2
			&\le C\left(\sigma^{1/4}\Theta^{-1/2}\|\theta_t\|_2^{1/2}\right)\left(\varepsilon_1^{1/4}\sigma^{1/2}\Theta^{\frac{\beta - 2}{4}}\|\theta_{xt}\|_2^{1/2}\right) \\
			&\quad \times \left(\varepsilon_1^{-1/4} m^{-1}\sigma^{1/4}\Theta^{\frac{3\beta}{4} - 2}\|\theta_x\|_2^2\right)\\
			&\le \frac{1}{6}\mathcal{D}_1 + \varepsilon_1\mathcal{D}_2 + C\varepsilon_1^{-1/2} m^{-2}\sigma^{1/2}\Theta^{\frac{3\beta}{2} - 4}\|\theta_x\|_2^4\\
			&\le \frac{1}{6}\mathcal{D}_1 + \varepsilon_1\mathcal{D}_2 + C\varepsilon_1^{-1/2} m^{-2} K_2\Theta^{-1/2} D_0.
		\end{align*}
		Putting these estimates into \eqref{hc:first_raw} , for every $\varepsilon_1 > 0$ and  $s \in (0, T)$,
		\begin{equation}
			\begin{aligned}
				\frac{\mathrm{d}}{\mathrm{d}s}\left(\sigma\Theta^{-1} H_u + \sigma\Theta^{-2} H_\theta\right) + \frac{1}{2}\mathcal{D}_1 &\le 2\varepsilon_1\mathcal{D}_2 + C m^{-2} M D_0 \\
				&\quad + C\varepsilon_1^{-1/2} m^{-2} K_2\Theta^{-1/2} D_0 + C\mathbf{1}_{[0, t_*]} m^{-2} M^3\Theta^{-\alpha}\mathcal{E}.
			\end{aligned} \label{hc:first_final}
		\end{equation}
		
		\medskip
		\noindent\textbf{Step 2. Weighted time-derivative estimate.}
		Differentiating \eqref{eq:u} and \eqref{eq:theta} with respect to $t$ and using $v_t = u_x$, we have
		\begin{align*}
			u_{tt} &= \left[\frac{\theta^\alpha}{v} u_{xt} + \frac{\alpha\theta^{\alpha - 1}\theta_t}{v} u_x - \frac{\theta^\alpha}{v^2} u_x^2 - \frac{\theta_t}{v} + \frac{\theta}{v^2} u_x\right]_x,\\
			\theta_{tt} &= \left[\frac{\theta^\beta}{v}\theta_{xt} + \frac{\beta\theta^{\beta - 1}\theta_t}{v}\theta_x - \frac{\theta^\beta}{v^2} u_x\theta_x\right]_x + \frac{\alpha\theta^{\alpha - 1}\theta_t}{v} u_x^2 + \frac{2\theta^\alpha}{v} u_x u_{xt} - \frac{\theta^\alpha}{v^2} u_x^3 \\
			&\quad - \frac{\theta_t}{v} u_x - \frac{\theta}{v} u_{xt} + \frac{\theta}{v^2} u_x^2.
		\end{align*}
		Multiplying the first equation by $\Theta u_t$ and the second by $\theta_t$, integrating by parts over $\mathbb{R}$, and adding the results, the two leading pressure-coupling terms cancel into $\int_{\mathbb{R}} \frac{\Theta - \theta}{v}\theta_t u_{xt}\,\mathrm{d}x$, yielding
		\begin{equation}
			\frac{1}{2}\frac{\mathrm{d}}{\mathrm{d}s}\left(\Theta\|u_t\|_2^2 + \|\theta_t\|_2^2\right) + \Theta\int_{\mathbb{R}} \frac{\theta^\alpha}{v} u_{xt}^2\,\mathrm{d}x + \int_{\mathbb{R}} \frac{\theta^\beta}{v}\theta_{xt}^2\,\mathrm{d}x = \int_{\mathbb{R}} \frac{\Theta - \theta}{v}\theta_t u_{xt}\,\mathrm{d}x + \sum_{j=1}^{10} T_j, \label{hc:sym_id}
		\end{equation}
		where
		\begin{align*}
			T_1 &= -\Theta\int_{\mathbb{R}} \frac{\theta}{v^2} u_x u_{xt}\,\mathrm{d}x, &
			T_2 &= -\alpha\Theta\int_{\mathbb{R}} \frac{\theta^{\alpha - 1}\theta_t}{v} u_x u_{xt}\,\mathrm{d}x,\\
			T_3 &= \Theta\int_{\mathbb{R}} \frac{\theta^\alpha}{v^2} u_x^2 u_{xt}\,\mathrm{d}x, &
			T_4 &= -\int_{\mathbb{R}} \frac{u_x}{v}\theta_t^2\,\mathrm{d}x,\\
			T_5 &= \int_{\mathbb{R}} \frac{\theta}{v^2} u_x^2\theta_t\,\mathrm{d}x, &
			T_6 &= -\int_{\mathbb{R}} \frac{\theta^\alpha}{v^2} u_x^3\theta_t\,\mathrm{d}x,\\
			T_7 &= \alpha\int_{\mathbb{R}} \frac{\theta^{\alpha - 1}}{v}\theta_t^2 u_x^2\,\mathrm{d}x, &
			T_8 &= 2\int_{\mathbb{R}} \frac{\theta^\alpha}{v} u_x u_{xt}\theta_t\,\mathrm{d}x,\\
			T_9 &= -\beta\int_{\mathbb{R}} \frac{\theta^{\beta - 1}}{v}\theta_t\theta_x\theta_{xt}\,\mathrm{d}x, &
			T_{10} &= \int_{\mathbb{R}} \frac{\theta^\beta}{v^2} u_x\theta_x\theta_{xt}\,\mathrm{d}x.
		\end{align*}
		
		Multiplying \eqref{hc:sym_id} by $\sigma^2\Theta^{-2}$, the dissipation on the left-hand side is bounded below by $2 c_0 M^{-1}\mathcal{D}_2$ for a constant $c_0 > 0$, while the weight-derivative term satisfies
		\begin{equation*}
			\sigma\sigma'\left(\Theta^{-1}\|u_t\|_2^2 + \Theta^{-2}\|\theta_t\|_2^2\right) \le \mathcal{D}_1.
		\end{equation*}
		Set $\varepsilon_2 \triangleq \frac{c_0}{5} M^{-1}$. We estimate each term on the right-hand side of \eqref{hc:sym_id} multiplied by $\sigma^2\Theta^{-2}$ as follows.
		
		First, by \eqref{eq:apriori}, Cauchy--Schwarz, Young's inequality, and \eqref{hc:weightrel}, we have
		\begin{align*}
			\sigma^2\Theta^{-2}\left|\int_{\mathbb{R}} \frac{\Theta - \theta}{v}\theta_t u_{xt}\,\mathrm{d}x\right|
			&\le C m^{-1}\sigma^2\Theta^{-1}\|\theta_t\|_2\|u_{xt}\|_2\\
			&\le \varepsilon_2\mathcal{D}_2 + C m^{-2} M(\sigma\Theta^{1 - \alpha})\left(\sigma\Theta^{-2}\|\theta_t\|_2^2\right) \\
			&\le \varepsilon_2\mathcal{D}_2 + C m^{-2} M \mathcal{D}_1.
		\end{align*}
		For $T_1$, since $\sigma^2\Theta^{1 - \alpha} = (\sigma\Theta^{1 - \alpha})^2\Theta^{\alpha - 1} \le \Theta^{\alpha - 1}$, Young's inequality gives
		\begin{equation*}
			\sigma^2\Theta^{-2}|T_1| \le C m^{-2}\sigma^2\|u_x\|_2\|u_{xt}\|_2 \le \varepsilon_2\mathcal{D}_2 + C m^{-4} M D_0.
		\end{equation*}
		For $T_2$ and $T_8$, applying $\|\theta_t\|_\infty \le \sqrt{2}\|\theta_t\|_2^{1/2}\|\theta_{xt}\|_2^{1/2}$, \eqref{hc:gradboot}, \eqref{hc:weightrel}, and Young's inequality yields
		\begin{align*}
			\sigma^2\Theta^{-2}\left(|T_2| + |T_8|\right)
			&\le C m^{-1}\sigma^2\Theta^{\alpha - 2}\|\theta_t\|_\infty\|u_x\|_2\|u_{xt}\|_2\\
			&\le C m^{-1} K_2^{1/2}\left(\sigma^{-1}\Theta^{-\beta}\right)^{1/4}\left(\sigma\Theta^{-2}\|\theta_t\|_2^2\right)^{1/4} \\
			&\quad \times \left(\sigma^2\Theta^{\beta - 2}\|\theta_{xt}\|_2^2\right)^{1/4}\left(\sigma^2\Theta^{\alpha - 1}\|u_{xt}\|_2^2\right)^{1/2}\\
			&\le C m^{-1} K_2^{1/2}\Theta^{-1/4}\left(\mathcal{D}_1 + \mathcal{D}_2\right).
		\end{align*}
		For $T_3$ and $T_{10}$, \eqref{hc:baseline} and Young's inequality give
		\begin{align*}
			\sigma^2\Theta^{-2}\left(|T_3| + |T_{10}|\right) &\le C m^{-2} M \sigma\left(\Theta^{\alpha - 1}\|u_x\|_2\|u_{xt}\|_2 + \Theta^{\beta - 2}\|\theta_x\|_2\|\theta_{xt}\|_2\right) \\
			&\le 2\varepsilon_2\mathcal{D}_2 + C m^{-4} M^3 D_0.
		\end{align*}
		For $T_4$ and $T_5$, \eqref{hc:baseline} and $\sigma\|u_x\|_2^2 \le D_0$ yield
		\begin{equation*}
			\sigma^2\Theta^{-2}\left(|T_4| + |T_5|\right) \le C m^{-2} M\left(\sigma\Theta^{-2}\|\theta_t\|_2^2 + \sigma\Theta^{-1}\|u_x\|_2\|\theta_t\|_2\right) \le C m^{-2} M \mathcal{D}_1 + C m^{-2} M D_0.
		\end{equation*}
		For $T_6$, using \eqref{hc:baseline}, $\|\theta_t\|_\infty \le \sqrt{2}\|\theta_t\|_2^{1/2}\|\theta_{xt}\|_2^{1/2}$, and Young's inequality with $\varepsilon_2 = \frac{c_0}{5} M^{-1}$, we obtain
		\begin{equation*}
			\sigma^2\Theta^{-2}|T_6| \le C m^{-2} M \sigma\Theta^{\alpha - 2}\|\theta_t\|_\infty\|u_x\|_2^2 \le \mathcal{D}_1 + \varepsilon_2\mathcal{D}_2 + C m^{-4} M^{5/2} K_2\Theta^{-1/2} D_0.
		\end{equation*}
		For $T_7$, applying $\|\theta_t\|_\infty^2 \le 2\|\theta_t\|_2\|\theta_{xt}\|_2$, \eqref{hc:gradboot}, and \eqref{hc:weightrel} gives
		\begin{align*}
			\sigma^2\Theta^{-2}|T_7| &\le C m^{-1} K_2\left(\sigma^{-1}\Theta^{-\beta}\right)^{1/2}\left(\sigma\Theta^{-2}\|\theta_t\|_2^2\right)^{1/2}\left(\sigma^2\Theta^{\beta - 2}\|\theta_{xt}\|_2^2\right)^{1/2} \\
			&\le C m^{-1} K_2\Theta^{-1/2}\left(\mathcal{D}_1 + \mathcal{D}_2\right).
		\end{align*}
		Finally, for $T_9$, applying $\|\theta_t\|_\infty \le \sqrt{2}\|\theta_t\|_2^{1/2}\|\theta_{xt}\|_2^{1/2}$, \eqref{hc:gradboot}, \eqref{hc:weightrel}, and Young's inequality gives
		\begin{align*}
			\sigma^2\Theta^{-2}|T_9| &\le C m^{-1} K_2^{1/2}\left(\sigma^{-1}\Theta^{-\beta}\right)^{1/4}\left(\sigma\Theta^{-2}\|\theta_t\|_2^2\right)^{1/4}\left(\sigma^2\Theta^{\beta - 2}\|\theta_{xt}\|_2^2\right)^{3/4} \\
			&\le C m^{-1} K_2^{1/2}\Theta^{-1/4}\left(\mathcal{D}_1 + \mathcal{D}_2\right).
		\end{align*}
		Combining all estimates above, absorbing $5\varepsilon_2\mathcal{D}_2 = c_0 M^{-1}\mathcal{D}_2$ into the left-hand side, and using $K_0 \ge 1$, $0 < \underline{v} \le 1$, and $0 < m < 1 < M$, we obtain constants $c_0 > 0$ and $C_0 \ge 1$, such that for  $s \in (0, T)$,
		\begin{align}
			&\frac{1}{2}\frac{\mathrm{d}}{\mathrm{d}s}\left[\sigma^2\left(\Theta^{-1}\|u_t\|_2^2 + \Theta^{-2}\|\theta_t\|_2^2\right)\right] + c_0 M^{-1}\mathcal{D}_2 \nonumber\\
			&\quad \le C_0 m^{-2} M \mathcal{D}_1 + C m^{-4} M^3\left(1 + K_2\Theta^{-1/2}\right)D_0 \nonumber\\
			&\qquad + C K_0 \underline{v}^{-1} m^{-2} M^2\left(K_2^{1/2}\Theta^{-1/4} + K_2\Theta^{-1/2}\right)\left(\mathcal{D}_1 + \mathcal{D}_2\right). \label{hc:mat_final}
		\end{align}
		
		\medskip
		\noindent\textbf{Step 3. Closing the weighted energy estimate.}
		To absorb $C_0 m^{-2} M \mathcal{D}_1$ in \eqref{hc:mat_final} and $2\varepsilon_1\mathcal{D}_2$ in \eqref{hc:first_final}, choose
		\begin{equation*}
			\vartheta \triangleq \frac{1}{4 C_0} m^2 M^{-1} \in (0, 1), \qquad \varepsilon_1 \triangleq \frac{\vartheta c_0}{4 M},
		\end{equation*}
		and define
		\begin{equation*}
			W(s) \triangleq \sigma\Theta^{-1} H_u(s) + \sigma\Theta^{-2} H_\theta(s) + \frac{\vartheta\sigma^2}{2}\left(\Theta^{-1}\|u_t(s)\|_2^2 + \Theta^{-2}\|\theta_t(s)\|_2^2\right) + L m^{-2} M^3\Theta^{-\alpha - \ell}\mathcal{E}(s).
		\end{equation*}
		For $L = L(\alpha) > 0$ sufficiently large, Cauchy's inequality, \eqref{eq:basic-presL2}, and $\sigma \le \Theta^{-\ell}$ give
		\begin{equation}
			c\vartheta\mathcal{A}(s) \le W(s) \le C m^{-1}\mathcal{A}(s) + C m^{-2} M^3\Theta^{-\alpha - \ell}\mathcal{E}(s). \label{hc:Wequiv}
		\end{equation}
		Adding \eqref{hc:first_final} and $\vartheta$ times \eqref{hc:mat_final}, and using $\mathcal{E}'(s) \le 0$ from \eqref{eq:basic-id}, $0 < \delta_3 \le \frac{1}{4}$, and $\vartheta(\mathcal{D}_1 + \mathcal{D}_2) \le \mathcal{D}_1 + \vartheta\mathcal{D}_2$, we obtain on $[0, T]$,
		\begin{equation}
			\begin{aligned}
				W'(s) + \tilde{c}_0 M^{-1}\left(\mathcal{D}_1 + \vartheta\mathcal{D}_2\right) &\le C m^{-2} M^2\left(1 + m^{-1} K_2\Theta^{-1/2}\right) D_0 + C\mathbf{1}_{[0, t_*]} m^{-2} M^3\Theta^{-\alpha}\mathcal{E} \\
				&\quad + \widetilde{C}_1 K_0 \underline{v}^{-1} m^{-2} M^2(1 + K_2)\Theta^{-\delta_3}\left(\mathcal{D}_1 + \vartheta\mathcal{D}_2\right),
			\end{aligned} \label{hc:Wdiff}
		\end{equation}
		where $\tilde{c}_0 \triangleq \frac{1}{2}\min\{\frac{1}{2}, c_0\} > 0$. Choosing $\bar{C}_2 = \bar{C}_2(\alpha, \beta) \ge 2$ sufficiently large in \eqref{hc:Theta3} so that $\widetilde{C}_1 \le \bar{C}_2\min\{\frac{\tilde{c}_0}{2}, 1\}$, every $\Theta \ge \Theta_3(K_0, \underline{v}, m, M, K_2)$ satisfies
		\begin{equation*}
			\widetilde{C}_1 K_0 \underline{v}^{-1} m^{-2} M^2(1 + K_2)\Theta^{-\delta_3} \le \frac{\tilde{c}_0}{2} M^{-1} \qquad \text{and} \qquad m^{-1} K_2\Theta^{-1/2} \le 1.
		\end{equation*}
	 Integrating over $[0, s]$ ($s \in [0, T]$) and noting that
		\begin{equation*}
			\int_0^{\min\{T, t_*\}} m^{-2} M^3\Theta^{-\alpha}\mathcal{E}(r)\,\mathrm{d}r \le C K_0^2 \underline{v}^{-2} m^{-2} M^3 t_*\Theta^{1 - \alpha} \le C K_0^2 \underline{v}^{-2} m^{-2} M^3
		\end{equation*}
		by \eqref{eq:basic-id}, \eqref{eq:E0-bound}, and \eqref{hc:weightrel}, we deduce from Lemma~\ref{hc:lem:initial}, \eqref{eq:basic-est}, \eqref{eq:E0-bound}, and \eqref{hc:Wequiv} that
		\begin{equation*}
			W(s) + \frac{\tilde{c}_0}{2} M^{-1}\int_0^s \mathcal{D}_1(r)\,\mathrm{d}r \le W(0) + C K_0^2 \underline{v}^{-2} m^{-2} M^4 \le C K_0^4 \underline{v}^{-4} m^{-2} M^4.
		\end{equation*}
		Finally, using $W(s) \ge c\vartheta\mathcal{A}(s)$ and $\min\{c\vartheta,\, \frac{\tilde{c}_0}{2} M^{-1}\} \ge c' m^2 M^{-1}$, we obtain \eqref{hc:strict_Y} with a constant $C_4 = C_4(\alpha, \beta) \ge \max\{C_3, 1\}$ independent of $K_2, K_0, \underline{v}, \overline{v}, m, M, T$, and $\Theta$.
	\end{proof}
	
	Next, we close the pointwise bounds on $v$ and $\theta$ together with the unweighted $H^1$ energy--dissipation estimate in the case $\beta > n + 1$.
	
	\begin{proposition}\label{hc:prop:closure}
		Fix $m = \frac{1}{4}\underline{v}$, $M = 4\overline{v}$, set $\delta_4 \triangleq \min\left\{\delta_3,\, \frac{\alpha - \ell}{2}\right\} > 0$ and
		\begin{equation*}
			K_2 \triangleq 2 C_5(K_0, \underline{v}, m, M) = 2^{19} C_4 K_0^4 \underline{v}^{-8} \overline{v}^5.
		\end{equation*}
		There exists a constant $\bar{C}_3 = \bar{C}_3(\alpha, \beta) \ge 1$ such that, with
		\begin{equation}
			\begin{aligned}
				\Theta_4 \triangleq \max\Biggl\{& 2,\ 8 C_S K_0,\ \left(2^{10} \bar{C}_2 K_0 \underline{v}^{-3} \overline{v}^3 \left(1 + 2^{19} C_4 K_0^4 \underline{v}^{-8} \overline{v}^5\right)\right)^{1/\delta_3},\left(2^{28} \bar{C}_3 K_0^6 \underline{v}^{-12} \overline{v}^7\right)^{1/\delta_4}\Biggr\},
			\end{aligned} \label{hc:Theta4}
		\end{equation}
		where $C_4$ and $\bar{C}_2$ are the constants from Lemma~\ref{hc:lem:energy}, if $\Theta \ge \Theta_4$ and \eqref{eq:apriori}, \eqref{hc:barrier_assump} hold, then $\widetilde{Y}(T) \le C_5(K_0, \underline{v}, m, M) < K_2$,
		\begin{equation}
			\frac{1}{2}\underline{v} \le v(x, t) \le 2\overline{v}, \qquad \frac{3}{4}\Theta \le \theta(x, t) \le \frac{5}{4}\Theta, \qquad (x, t) \in \mathbb{R} \times [0, T], \label{hc:closed}
		\end{equation}
		and
		\begin{equation}
			 \|(v - 1, u, \theta - \Theta)(t)\|_{H^1}^2 + \int_0^T \left(\|v_x\|_2^2 + \|(u_x, \theta_x)\|_{H^1}^2 + \|(u_t, \theta_t)\|_2^2\right)\mathrm{d}t \le \mathcal{M}(\Theta), \label{hc:H1}
		\end{equation}
		where $\mathcal{M}(\Theta) > 0$ is independent of $T$.
	\end{proposition}
	
	\begin{proof}
		At $m = \frac{1}{4}\underline{v}$, $M = 4\overline{v}$, and $K_2 = 2^{19} C_4 K_0^4 \underline{v}^{-8} \overline{v}^5$, the threshold \eqref{hc:Theta4} satisfies
		\begin{equation*}
			\Theta_4 = \max\left\{\Theta_3(K_0, \underline{v}, m, M, K_2),\ \left(4 \bar{C}_3 K_0^6 \underline{v}^{-6} m^{-6} M^7\right)^{1/\delta_4}\right\} \ge \Theta_3(K_0, \underline{v}, m, M, K_2).
		\end{equation*}
		Hence Lemma~\ref{hc:lem:energy} yields $\widetilde{Y}(T) \le C_5(K_0, \underline{v}, m, M) < K_2$ on $[0, T]$.
		
		First, combining \eqref{eq:GN}, \eqref{eq:basic-est}, \eqref{hc:weightrel}, and \eqref{hc:strict_Y} gives, for all $t \in [0, T]$,
		\begin{equation}
			\begin{aligned}
				\frac{\|\theta(t) - \Theta\|_\infty^4}{\Theta^4} &\le 4\left\|\frac{\theta(t)}{\Theta} - 1\right\|_2^2\Theta^{-2}\|\theta_x(t)\|_2^2 \\
				&\le C K_0^2 \underline{v}^{-2} M^2 \Theta^{-2}\|\theta_x(t)\|_2^2 \le CC_5(K_0, \underline{v}, m, M) K_0^2 \underline{v}^{-2} M^2 \Theta^{-1}.
			\end{aligned} \label{hc:tempboot}
		\end{equation}
		Substituting $C_5 (K_0, \underline{v}, m, M) = C_4 K_0^4 \underline{v}^{-4} m^{-4} M^5$ into \eqref{hc:tempboot} yields, for a constant $\bar{C}_3 = \bar{C}_3(\alpha, \beta) \ge 1$,
		\begin{equation}
			\sup_{0 \le t \le T}\frac{\|\theta(t) - \Theta\|_\infty}{\Theta} \le \bar{C}_3 K_0^{3/2} \underline{v}^{-3/2} m^{-1} M^{7/4}\Theta^{-1/4}. \label{hc:temp_closed}
		\end{equation}
		Since $K_0 \ge 1$, $0 < \underline{v} \le 1$, $0 < m < 1 < M$, and $\Theta \ge 2$ with $\delta_4 \le \delta_3 \le \frac{1}{4}$, for all $\Theta \ge \Theta_4$ defined in \eqref{hc:Theta4}, \eqref{hc:temp_closed} gives $\sup_{0 \le t \le T}\frac{\|\theta(t) - \Theta\|_\infty}{\Theta} \le \bar{C}_3 K_0^6 \underline{v}^{-6} m^{-6} M^7 \Theta_4^{-\delta_4} \le \frac{1}{4}$, whence $\frac{3}{4}\Theta \le \theta(x, t) \le \frac{5}{4}\Theta$.
		
		Next, for $g \triangleq F/\theta^\alpha$ in the representation \eqref{mc:vrep}, \eqref{eq:apriori-coeff} and \eqref{eq:basic-Finf} give
		\begin{equation}
			|g(x, r)| \le C m^{-1/2}\Theta^{-\frac{\alpha}{2}}\|u_x(r)\|_2^{1/2}\|u_t(r)\|_2^{1/2} + C K_0^{1/2} \underline{v}^{-1/2} m^{-1/2} M^{1/2}\Theta^{\frac{1}{2} - \alpha}\|u_t(r)\|_2^{1/2}, \label{hc:gbound}
		\end{equation}
		while \eqref{eq:basic-est} and \eqref{hc:strict_Y} provide
		\begin{equation}
			\int_0^T \|u_x(r)\|_2^2\,\mathrm{d}r \le C K_0^2 \underline{v}^{-2} M^2\Theta^{1 - \alpha}, \qquad \int_0^T \sigma(r)\|u_t(r)\|_2^2\,\mathrm{d}r \le C_5\Theta. \label{hc:ginputs}
		\end{equation}
		We split the time integral of $|g|$ at $t_* = \Theta^{-\ell}$.
		
		On $[0, T_e]$ (with $T_e \triangleq \min\{T, t_*\}$), we have $\sigma(r) \ge r$, so $\int_0^{T_e}\sigma(r)^{-\nu}\,\mathrm{d}r \le \frac{t_*^{1 - \nu}}{1 - \nu}$ for every $\nu \in (0, 1)$. Applying H\"older's inequality to \eqref{hc:gbound} and using \eqref{hc:ginputs} yields
		\begin{align*}
			&\int_0^{T_e} m^{-1/2}\Theta^{-\frac{\alpha}{2}}\|u_x\|_2^{1/2}\|u_t\|_2^{1/2}\,\mathrm{d}r \\
			&\quad \le m^{-1/2}\Theta^{-\frac{\alpha}{2}}\left(\int_0^{T_e}\|u_x\|_2^2\,\mathrm{d}r\right)^{1/4}\left(\int_0^{T_e}\sigma\|u_t\|_2^2\,\mathrm{d}r\right)^{1/4}\left(\int_0^{T_e}\sigma^{-1/2}\,\mathrm{d}r\right)^{1/2}\\
			&\quad \le C K_0^{1/2} \underline{v}^{-1/2} m^{-1/2} M^{1/2} C_5^{1/4}\Theta^{\frac{2 - 3\alpha - \ell}{4}} \le C K_0^{1/2} \underline{v}^{-1/2} m^{-1/2} M^{1/2} C_5^{1/4}\Theta^{-\delta_3},\\[4pt]
			&\int_0^{T_e} K_0^{1/2} \underline{v}^{-1/2} m^{-1/2} M^{1/2}\Theta^{\frac{1}{2} - \alpha}\|u_t\|_2^{1/2}\,\mathrm{d}r \\
			&\quad \le K_0^{1/2} \underline{v}^{-1/2} m^{-1/2} M^{1/2}\Theta^{\frac{1}{2} - \alpha}\left(\int_0^{T_e}\sigma\|u_t\|_2^2\,\mathrm{d}r\right)^{1/4}\left(\int_0^{T_e}\sigma^{-1/3}\,\mathrm{d}r\right)^{3/4}\\
			&\quad \le C K_0^{1/2} \underline{v}^{-1/2} m^{-1/2} M^{1/2} C_5^{1/4}\Theta^{\frac{3 - 4\alpha - 2\ell}{4}} \le C K_0^{1/2} \underline{v}^{-1/2} m^{-1/2} M^{1/2} C_5^{1/4}\Theta^{-\delta_3},
		\end{align*}
		and thus $\int_0^{T_e} |g(x, r)|\,\mathrm{d}r \le C K_0^{1/2} \underline{v}^{-1/2} m^{-1/2} M^{1/2} C_5^{1/4}\Theta^{-\delta_3}$.
		
		On $[t_*, T]$ (when $T > t_*$), we have $\sigma(r) = \Theta^{-\ell}$, so \eqref{hc:ginputs} gives $\int_{t_*}^T \|u_t(r)\|_2^2\,\mathrm{d}r \le C_5\Theta^{1 + \ell}$. For any $t_* \le s \le t \le T$, H\"older's and Young's inequalities yield, for every $\varepsilon > 0$,
		\begin{align*}
			\int_s^t |g(x, r)|\,\mathrm{d}r
			&\le C K_0^{1/2} \underline{v}^{-1/2} m^{-1/2} M^{1/2} C_5^{1/4}\left(\Theta^{\frac{2 + \ell - 3\alpha}{4}}(t - s)^{1/2} + \Theta^{\frac{3 + \ell - 4\alpha}{4}}(t - s)^{3/4}\right)\\
			&\le \varepsilon\Theta^{1 - \alpha}(t - s) + C_\varepsilon\left(K_0 \underline{v}^{-1} m^{-1} M C_5^{1/2}\Theta^{\frac{\ell - \alpha}{2}} + K_0^2 \underline{v}^{-2} m^{-2} M^2 C_5\Theta^{\ell - \alpha}\right).
		\end{align*}
		Since $\ell - \alpha = \max\{1 - 2\alpha,\, -\alpha\} < 0$ and $K_0, \underline{v}^{-1}, m^{-1}, M, C_5 \ge 1$, combining both intervals shows that for every $\varepsilon > 0$ and all $0 \le s \le t \le T$,
		\begin{equation}
			\int_s^t |g(x, r)|\,\mathrm{d}r \le \varepsilon\Theta^{1 - \alpha}(t - s) + C_\varepsilon K_0^2 \underline{v}^{-2} m^{-2} M^2 C_5 \Theta^{-\delta_4}. \label{hc:gincrement}
		\end{equation}
		
		Since $\frac{3}{4}\Theta \le \theta(x, r) \le \frac{5}{4}\Theta$, we have $\frac{\Theta}{\theta^\alpha(x, r)} \ge (\frac{4}{5})^\alpha\Theta^{1 - \alpha}$. Choosing $\varepsilon \triangleq \frac{1}{8}(\frac{4}{5})^\alpha$ in \eqref{hc:gincrement}, we obtain
		\begin{gather*}
			\left|\int_s^t g(x, r)\,\mathrm{d}r\right| \le \frac{1}{8}\int_s^t \frac{\Theta}{\theta^\alpha(x, r)}\,\mathrm{d}r + \tilde{\xi}_\Theta, \\
			\tilde{\xi}_\Theta \triangleq C_\varepsilon K_0^2 \underline{v}^{-2} m^{-2} M^2 C_5\Theta^{-\delta_4} \le \bar{C}_3 K_0^6 \underline{v}^{-6} m^{-6} M^7\Theta^{-\delta_4},
		\end{gather*}
		with $\bar{C}_3 = \bar{C}_3(\alpha, \beta) \ge 1$ controlling both \eqref{hc:temp_closed} and $\tilde{\xi}_\Theta$. Substituting this estimate and $\frac{3}{4}\frac{\Theta}{\theta^\alpha} \le \theta^{1 - \alpha} \le \frac{5}{4}\frac{\Theta}{\theta^\alpha}$ into the Duhamel representation \eqref{mc:vrep}, we obtain as in Step~2 of Lemma~\ref{mc:lem:closure} that
		\begin{equation*}
			e^{-\tilde{\xi}_\Theta}\frac{2}{3}\underline{v} \le e^{-\tilde{\xi}_\Theta}\min\left\{v_0(x),\, \frac{2}{3}\right\} \le v(x, t) \le e^{\tilde{\xi}_\Theta}\max\left\{v_0(x),\, \frac{10}{7}\right\} \le e^{\tilde{\xi}_\Theta}\frac{10}{7}\overline{v}.
		\end{equation*}
		By \eqref{hc:Theta4}, for all $\Theta \ge \Theta_4$ we directly have $\tilde{\xi}_\Theta \le \bar{C}_3 K_0^6 \underline{v}^{-6} m^{-6} M^7 \Theta_4^{-\delta_4} \le \frac{1}{4} < \log\frac{4}{3}$, whence $\frac{1}{2}\underline{v} \le v(x, t) \le 2\overline{v}$ on $\mathbb{R} \times [0, T]$.
		
		This establishes \eqref{hc:closed} on $\mathbb{R} \times [0, T]$ for all $\Theta \ge \Theta_4$. With $m = \frac{1}{4}\underline{v}$ and $M = 4\overline{v}$ fixed, dropping the $\Theta$- and $\sigma$-weights from \eqref{eq:basic-est} and \eqref{hc:strict_Y} yields the unweighted bound \eqref{mc:H1} with a constant $M_\Theta > 0$ independent of $T$. Since \eqref{hc:closed} and \eqref{mc:H1} hold, repeating the proof of Lemma~\ref{mc:lem:vx} yields \eqref{mc:vx_est}, and combining these bounds with \eqref{eq:basic-est} and \eqref{mc:H1} establishes \eqref{hc:H1}.
	\end{proof}

	\section{Proof of Theorem~\ref{thm:main}: the case \texorpdfstring{$\alpha = \frac{1}{2}$, $\beta > \frac{1}{2}$}{alpha = 1/2, beta > 1/2}}\label{sec:critical}
	
	In this section, we establish uniform-in-time a priori estimates for
	\begin{equation}
		\alpha = \frac{1}{2}, \qquad \beta > \frac{1}{2}. \label{cr:range}
	\end{equation}
	In contrast to the case $\alpha > \frac{1}{2}$, the effective viscous flux no longer supplies a small parameter in the momentum equation as $\Theta \to \infty$. Instead, under an acoustic rescaling, the viscosity becomes of order unity while the heat conductivity carries the large factor $\Theta^{\beta - 1/2} \to \infty$. Note that only the $H^1$ norm of the initial perturbation is needed in this section.
	
	Let $(v, u, \theta)$ be a strong solution on $\mathbb{R} \times [0, T]$ with $\alpha = \frac{1}{2}$, $K_0 \ge 1$, and $\underline{v} \le v_0(x) \le \overline{v}$. Introduce the acoustic time rescaling and rescaled unknowns
	\begin{equation}
		\tilde{t} \triangleq \Theta^{1/2} t, \qquad \tilde{T} \triangleq \Theta^{1/2} T, \qquad \tilde{u}(x, \tilde{t}) \triangleq \Theta^{-1/2} u(x, t), \qquad \tilde{\theta}(x, \tilde{t}) \triangleq \Theta^{-1}\theta(x, t), \label{cr:rescale}
	\end{equation}
	defining $\tilde{v}(x, \tilde{t}) \triangleq v(x, t)$, and setting $\Lambda \triangleq \Theta^{\beta - 1/2}$. We assume $\Theta$ satisfies \eqref{eq:initTheta} and $\Lambda \ge 1$. In the rescaled variables, \eqref{eq:v}, \eqref{eq:u}, and \eqref{eq:theta} take the form
	\begin{equation}
		\begin{cases}
			v_{\tilde{t}} = \tilde{u}_x,\\[2pt]
			\tilde{u}_{\tilde{t}} + \left(\dfrac{\tilde{\theta}}{v}\right)_x = \left(\dfrac{\tilde{\theta}^{1/2}}{v}\tilde{u}_x\right)_x,\\[8pt]
			\tilde{\theta}_{\tilde{t}} = \Lambda\left(\dfrac{\tilde{\theta}^\beta}{v}\tilde{\theta}_x\right)_x + \dfrac{\tilde{\theta}^{1/2}}{v}\tilde{u}_x^2 - \dfrac{\tilde{\theta}}{v}\tilde{u}_x,
		\end{cases} \label{cr:system}
	\end{equation}
	on $\mathbb{R} \times (0, \tilde{T})$, with far-field state $(1, 0, 1)$ as $|x| \to \infty$, and initial data satisfying
	\begin{gather}
		\underline{v} \le v_0(x) \le \overline{v}, \qquad \frac{7}{8} \le \tilde{\theta}_0(x) \le \frac{9}{8}, \qquad x \in \mathbb{R}, \label{cr:initbounds}\\
		\|v_0 - 1\|_{H^1} \le K_0, \qquad \|\tilde{u}_0\|_{H^1} \le K_0\Theta^{-1/2}, \qquad \|\tilde{\theta}_0 - 1\|_{H^1} \le K_0\Theta^{-1}. \label{cr:initH1}
	\end{gather}
	
	For a constant $K_3 \ge 2$ to be fixed later independently of $\tilde{T}$ and $\Theta$, we make the a priori assumption on $\mathbb{R} \times [0, \tilde{T}]$ that
	\begin{equation}
		K_3^{-1} \le v(x, \tilde{t}) \le K_3, \qquad \frac{1}{2} \le \tilde{\theta}(x, \tilde{t}) \le 2, \qquad \mathcal{N}_{\tilde{T}} \le K_3, \label{cr:boot}
	\end{equation}
	where
	\begin{equation}
		\mathcal{N}_{\tilde{T}} \triangleq \sup_{0 \le \tilde{t} \le \tilde{T}}\left(\|v(\tilde{t}) - 1\|_{H^1}^2 + \|\tilde{u}(\tilde{t})\|_{H^1}^2 + \|\tilde{\theta}(\tilde{t}) - 1\|_{H^1}^2\right) + \int_0^{\tilde{T}} \left(\|v_x\|_2^2 + \|\tilde{u}_x\|_{H^1}^2\right)\mathrm{d}\tilde{t}. \label{cr:NT}
	\end{equation}
	Throughout this section, $C, c > 0$, $C_j$ denote positive constants depending only on $\beta, K_0, \underline{v}$, and $\overline{v}$ \textup{(}independent of $K_3, \tilde{T}, \Theta$, and $N \in \mathbb{Z}$\textup{)}.
	
	Multiplying the three equations of \eqref{cr:system} by $1 - v^{-1}$, $\tilde{u}$, and $1 - \tilde{\theta}^{-1}$, respectively, adding the results, and integrating over $\mathbb{R} \times (0, \tilde{t})$, we obtain the basic entropy identity
	\begin{equation}
		\int_{\mathbb{R}} \left(\frac{1}{2}\tilde{u}^2 + \Phi(v) + \Phi(\tilde{\theta})\right)\mathrm{d}x + \int_0^{\tilde{t}} \int_{\mathbb{R}} \left(\frac{\tilde{\theta}^{-1/2}\tilde{u}_x^2}{v} + \Lambda\frac{\tilde{\theta}^{\beta - 2}\tilde{\theta}_x^2}{v}\right)\mathrm{d}x\,\mathrm{d}\tau = E_0 \le K_0^2 \underline{v}^{-1}, \label{cr:entropy}
	\end{equation}
	where $E_0 \triangleq \int_{\mathbb{R}} \left(\frac{1}{2}\tilde{u}_0^2 + \Phi(v_0) + \Phi(\tilde{\theta}_0)\right)\mathrm{d}x$. In view of \eqref{cr:boot} and \eqref{cr:entropy}, we immediately obtain
	\begin{equation}
		\sup_{0 \le \tilde{t} \le \tilde{T}}\left(\|\tilde{u}(\tilde{t})\|_2^2 + \|\tilde{\theta}(\tilde{t}) - 1\|_2^2\right) + \int_0^{\tilde{T}} \int_{\mathbb{R}} \left(\frac{\tilde{u}_x^2}{v} + \Lambda\frac{\tilde{\theta}_x^2}{v}\right)\mathrm{d}x\,\mathrm{d}\tilde{t} \le C. \label{cr:basic}
	\end{equation}
	Moreover, by Jensen's inequality and \eqref{cr:entropy}, there exist positive constants $m_0$ and $M_0$, depending only on $K_0$ and $\underline{v}$, such that
	\begin{equation}
		m_0 \le \int_N^{N + 1} v(x, \tilde{t})\,\mathrm{d}x \le M_0, \qquad N \in \mathbb{Z},\ \tilde{t} \in [0, \tilde{T}]. \label{cr:cellmean}
	\end{equation}
	
	We split the momentum stress conservatively around unit viscosity:
	\begin{equation}
		\tilde{u}_{\tilde{t}} = \widetilde{F}_x, \qquad \widetilde{F} \triangleq \frac{\tilde{u}_x}{v} - \frac{\tilde{\theta}}{v} + r, \qquad r \triangleq \frac{(\tilde{\theta}^{1/2} - 1)\tilde{u}_x}{v}. \label{cr:stress}
	\end{equation}
	
	We first estimate the viscosity perturbation $r$ in \eqref{cr:stress}.
	
	\begin{lemma}\label{cr:lem:r}
		Under the assumptions of Theorem~\ref{thm:main} and the a priori assumption \eqref{cr:boot}, it holds that
		\begin{equation}
			\int_0^{\tilde{T}} \|\tilde{\theta}(\tau) - 1\|_\infty^4\,\mathrm{d}\tau \le C K_3\Lambda^{-1}, \qquad \int_0^{\tilde{T}} \|\tilde{u}_x(\tau)\|_\infty^2\,\mathrm{d}\tau \le 2 K_3, \label{cr:oscM}
		\end{equation}
		and for every $\varepsilon > 0$ and all $0 \le s < \tilde{t} \le \tilde{T}$,
		\begin{equation}
			\int_s^{\tilde{t}} \|r(\tau)\|_\infty\,\mathrm{d}\tau \le \varepsilon(\tilde{t} - s) + C_\varepsilon K_3^{7/3}\Lambda^{-1/3}. \label{cr:rint}
		\end{equation}
	\end{lemma}
	
	\begin{proof}
		By \eqref{cr:boot} and \eqref{cr:basic}, $\int_0^{\tilde{T}} \|\tilde{\theta}_x\|_2^2\,\mathrm{d}\tau \le C K_3\Lambda^{-1}$. Applying \eqref{eq:GN} together with \eqref{cr:basic} and \eqref{cr:boot} gives
		\begin{align*}
			\int_0^{\tilde{T}} \|\tilde{\theta} - 1\|_\infty^4\,\mathrm{d}\tau &\le 4\sup_{0 \le \tau \le \tilde{T}}\|\tilde{\theta}(\tau) - 1\|_2^2 \int_0^{\tilde{T}} \|\tilde{\theta}_x(\tau)\|_2^2\,\mathrm{d}\tau \le C K_3\Lambda^{-1},\\
			\int_0^{\tilde{T}} \|\tilde{u}_x\|_\infty^2\,\mathrm{d}\tau &\le 2\left(\int_0^{\tilde{T}} \|\tilde{u}_x\|_2^2\,\mathrm{d}\tau\right)^{1/2}\left(\int_0^{\tilde{T}} \|\tilde{u}_{xx}\|_2^2\,\mathrm{d}\tau\right)^{1/2} \le 2 K_3,
		\end{align*}
		which proves \eqref{cr:oscM}. Since $|\tilde{\theta}^{1/2} - 1| \le |\tilde{\theta} - 1|$ and $v \ge K_3^{-1}$, we have $\|r\|_\infty \le K_3\|\tilde{\theta} - 1\|_\infty\|\tilde{u}_x\|_\infty$. Applying H\"older's and Young's inequalities yields
		\begin{align*}
			\int_s^{\tilde{t}} \|r(\tau)\|_\infty\,\mathrm{d}\tau &\le K_3\left(\int_s^{\tilde{t}} \|\tilde{\theta} - 1\|_\infty^4\,\mathrm{d}\tau\right)^{1/4}\left(\int_s^{\tilde{t}} \|\tilde{u}_x\|_\infty^2\,\mathrm{d}\tau\right)^{1/2}(\tilde{t} - s)^{1/4}\\
			&\le C K_3^{7/4}\Lambda^{-1/4}(\tilde{t} - s)^{1/4} \le \varepsilon(\tilde{t} - s) + C_\varepsilon K_3^{7/3}\Lambda^{-1/3},
		\end{align*}
		proving \eqref{cr:rint}.
	\end{proof}
	
	Using Lemma~\ref{cr:lem:r}, we establish uniform positive lower and upper bounds for the specific volume $v$.
	
	\begin{lemma}\label{cr:lem:vbounds}
		Under the assumptions of Theorem~\ref{thm:main} and a priori assumption \eqref{cr:boot}, there exist positive constants $\underline{v}_*, \overline{v}_*$ and $C_6$ independent of $K_3, \tilde{T}$, and $\Theta$, such that if
		\begin{equation}
			C_6 K_3^{7/3}\Lambda^{-1/3} \le 1, \label{cr:Lambda_v}
		\end{equation}
		then
		\begin{equation}
			\underline{v}_* \le v(x, \tilde{t}) \le \overline{v}_*, \qquad (x, \tilde{t}) \in \mathbb{R} \times [0, \tilde{T}], \label{cr:vbounds}
		\end{equation}
		and consequently,
		\begin{equation}
			\int_0^{\tilde{T}} \left(\|\tilde{u}_x\|_2^2 + \Lambda\|\tilde{\theta}_x\|_2^2\right)\mathrm{d}\tilde{t} \le C, \qquad \int_0^{\tilde{T}} \|\tilde{\theta} - 1\|_\infty^4\,\mathrm{d}\tilde{t} \le C\Lambda^{-1}. \label{cr:diss_clean}
		\end{equation}
	\end{lemma}
	
	\begin{proof}
		For each $N \in \mathbb{Z}$ and $x \in [N, N + 1]$, define
		\begin{gather*}
			B_N(x, \tilde{t}) \triangleq v_0(x)\exp\left\{\int_N^x \left(\tilde{u}(y, \tilde{t}) - \tilde{u}_0(y)\right)\mathrm{d}y - \int_0^{\tilde{t}} r(x, \tau)\,\mathrm{d}\tau\right\}, \\
			Y_N(\tilde{t}) \triangleq \exp\left\{\int_0^{\tilde{t}} \widetilde{F}(N, \tau)\,\mathrm{d}\tau\right\}.
		\end{gather*}
		Integrating $\tilde{u}_{\tilde{t}} = \widetilde{F}_x$ over $[N, x] \times [0, \tilde{t}]$ and using $\widetilde{F} = (\log v)_{\tilde{t}} - \tilde{\theta}/v + r$ gives
		\begin{equation*}
			\frac{v(x, \tilde{t})}{B_N(x, \tilde{t}) Y_N(\tilde{t})} = \exp\left\{\int_0^{\tilde{t}} \frac{\tilde{\theta}(x, \tau)}{v(x, \tau)}\,\mathrm{d}\tau\right\},
		\end{equation*}
		which, upon differentiating in $\tilde{t}$ and integrating from $s$ to $\tilde{t}$, yields for every $0 \le s \le \tilde{t} \le \tilde{T}$,
		\begin{equation}
			v(x, \tilde{t}) = \frac{B_N(x, \tilde{t}) Y_N(\tilde{t})}{B_N(x, s) Y_N(s)} v(x, s) + \int_s^{\tilde{t}} \frac{B_N(x, \tilde{t}) Y_N(\tilde{t})}{B_N(x, \tau) Y_N(\tau)}\tilde{\theta}(x, \tau)\,\mathrm{d}\tau. \label{cr:vrep}
		\end{equation}
		
		For every $0 \le s < \tilde{t} \le \tilde{T}$ and $x \in [N, N + 1]$, the initial factors $v_0(x)$ and $\tilde{u}_0$ cancel in the ratio
		\begin{equation*}
			\frac{B_N(x, \tilde{t})}{B_N(x, s)} = \exp\left\{\int_N^x \bigl(\tilde{u}(y, \tilde{t}) - \tilde{u}(y, s)\bigr)\,\mathrm{d}y - \int_s^{\tilde{t}} r(x, \tau)\,\mathrm{d}\tau\right\}.
		\end{equation*}
		Since $|x - N| \le 1$, Cauchy--Schwarz and \eqref{cr:basic} give
		\begin{equation*}
			\left|\int_N^x \bigl(\tilde{u}(y, \tilde{t}) - \tilde{u}(y, s)\bigr)\,\mathrm{d}y\right| \le \|\tilde{u}(\tilde{t})\|_2 + \|\tilde{u}(s)\|_2 \le C,
		\end{equation*}
		while Lemma~\ref{cr:lem:r} yields $\left|\int_s^{\tilde{t}} r(x, \tau)\,\mathrm{d}\tau\right| \le \int_s^{\tilde{t}} \|r(\tau)\|_\infty\,\mathrm{d}\tau \le \varepsilon(\tilde{t} - s) + C_\varepsilon K_3^{7/3}\Lambda^{-1/3}$ for every $\varepsilon > 0$. Combining these two bounds yields
		\begin{equation}
			C^{-1}\exp\left\{-\varepsilon(\tilde{t} - s) - C_\varepsilon K_3^{7/3}\Lambda^{-1/3}\right\} \le \frac{B_N(x, \tilde{t})}{B_N(x, s)} \le C\exp\left\{\varepsilon(\tilde{t} - s) + C_\varepsilon K_3^{7/3}\Lambda^{-1/3}\right\}. \label{cr:Bratio}
		\end{equation}
		To bound $Y_N(\tilde{t})/Y_N(s)$ from above, we integrate $\widetilde{F}(N, \tilde{t}) = \widetilde{F}(x, \tilde{t}) - \int_N^x \tilde{u}_{\tilde{t}}(y, \tilde{t})\,\mathrm{d}y$ over $x \in (N, N + 1)$:
		\begin{equation*}
			\widetilde{F}(N, \tilde{t}) = \int_N^{N + 1} \left(\frac{\tilde{\theta}^{1/2}\tilde{u}_x}{v} - \frac{\tilde{\theta}}{v}\right)\mathrm{d}x - H_N'(\tilde{t}), \qquad H_N(\tilde{t}) \triangleq \int_N^{N + 1} (N + 1 - y)\tilde{u}(y, \tilde{t})\,\mathrm{d}y,
		\end{equation*}
		where Cauchy--Schwarz and \eqref{cr:basic} yield $|H_N(\tilde{t})| \le \frac{1}{\sqrt{3}}\|\tilde{u}(\tilde{t})\|_2 \le C$ uniformly in $N \in \mathbb{Z}$ and $\tilde{t} \in [0, \tilde{T}]$. By Young's inequality, $\frac{\tilde{\theta}^{1/2}\tilde{u}_x}{v} \le \frac{\tilde{\theta}}{2 v} + \frac{\tilde{u}_x^2}{2 v}$. Using $\tilde{\theta} \ge \frac{1}{2}$, Jensen's inequality, and \eqref{cr:cellmean}, we obtain
		\begin{equation*}
			\int_N^{N + 1} \frac{\tilde{\theta}}{2 v}\,\mathrm{d}x \ge \frac{1}{4}\left(\int_N^{N + 1} v\,\mathrm{d}x\right)^{-1} \ge \frac{1}{4 M_0} \triangleq a_0 > 0.
		\end{equation*}
		Integrating $\widetilde{F}(N, \tau)$ over $[s, \tilde{t}]$ and using \eqref{cr:basic} gives $\int_s^{\tilde{t}} \widetilde{F}(N, \tau)\,\mathrm{d}\tau \le C - a_0(\tilde{t} - s)$. Fixing $\varepsilon \triangleq a_0 / 2$ in \eqref{cr:Bratio} and assuming \eqref{cr:Lambda_v} \textup{(}with $C_6 \triangleq C_{a_0/2}$\textup{)} therefore gives
		\begin{equation*}
			\frac{B_N(x, \tilde{t}) Y_N(\tilde{t})}{B_N(x, s) Y_N(s)} \le C e^{-\frac{a_0}{2}(\tilde{t} - s)}.
		\end{equation*}
		Taking $s = 0$ in \eqref{cr:vrep} and using $v_0 \le \overline{v}$ and $\tilde{\theta} \le 2$ immediately yields
		\begin{equation*}
			v(x, \tilde{t}) \le C e^{-\frac{a_0}{2}\tilde{t}}\overline{v} + 2 C\int_0^{\tilde{t}} e^{-\frac{a_0}{2}(\tilde{t} - \tau)}\,\mathrm{d}\tau \le \overline{v}_*.
		\end{equation*}
		
		To bound $v$ from below, set
		\begin{equation*}
			V_N(\tilde{t}) \triangleq \int_N^{N + 1} v\,\mathrm{d}x, \qquad U_N(x, \tilde{t}) \triangleq \int_N^x \tilde{u}\,\mathrm{d}y, \qquad A_N(\tilde{t}) \triangleq \frac{1}{V_N(\tilde{t})}\int_N^{N + 1} v U_N\,\mathrm{d}x.
		\end{equation*}
		By \eqref{cr:cellmean} and \eqref{cr:basic},
		\begin{equation*}
			m_0 \le V_N(\tilde{t}) \le M_0, \qquad \|U_N(\tilde{t})\|_{L^\infty(N, N + 1)} + |A_N(\tilde{t})| \le C.
		\end{equation*}
		Integrating $\tilde{u}_{\tilde{t}} = \widetilde{F}_x$ over $[N, x]$ gives $(U_N)_{\tilde{t}} = \widetilde{F}(x, \tilde{t}) - \widetilde{F}(N, \tilde{t})$. Differentiating $V_N A_N = \int_N^{N + 1} v U_N\,\mathrm{d}x$ and using $v_{\tilde{t}} = \tilde{u}_x$ together with $v\widetilde{F} = \tilde{u}_x - \tilde{\theta} + v r$, we obtain
		\begin{equation*}
			\widetilde{F}(N, \tilde{t}) = \frac{V_N'}{V_N} - A_N' - \frac{1}{V_N}\int_N^{N + 1} \tilde{\theta}\,\mathrm{d}x + \frac{1}{V_N}\int_N^{N + 1} \tilde{u}_x(U_N - A_N)\,\mathrm{d}x + \frac{1}{V_N}\int_N^{N + 1} v r\,\mathrm{d}x.
		\end{equation*}
		The pressure integral is bounded by $\tilde{\theta} \le 2$ and $V_N \ge m_0$. For the fourth term, Cauchy--Schwarz, \eqref{cr:basic}, and $V_N \le M_0$ yield
		\begin{equation*}
			\int_s^{\tilde{t}} \int_N^{N + 1} |\tilde{u}_x|\,\mathrm{d}x\,\mathrm{d}\tau \le \left(\int_s^{\tilde{t}} \int_N^{N + 1} \frac{\tilde{u}_x^2}{v}\,\mathrm{d}x\,\mathrm{d}\tau\right)^{\frac{1}{2}} \left(\int_s^{\tilde{t}} \int_N^{N + 1} v\,\mathrm{d}x\,\mathrm{d}\tau\right)^{\frac{1}{2}} \le C\sqrt{\tilde{t} - s}.
		\end{equation*}
		The last term is bounded by $\int_s^{\tilde{t}} \|r(\tau)\|_\infty\,\mathrm{d}\tau$, which is controlled by Lemma~\ref{cr:lem:r} and \eqref{cr:Lambda_v}. Integrating the identity for $\widetilde{F}(N, \tau)$ from $s$ to $\tilde{t}$, we therefore have
		\begin{align*}
			\int_s^{\tilde{t}} \widetilde{F}(N, \tau)\,\mathrm{d}\tau &\ge \log\frac{V_N(\tilde{t})}{V_N(s)} - A_N(\tilde{t}) + A_N(s) - C(\tilde{t} - s) - C\sqrt{\tilde{t} - s} - \frac{a_0}{2}(\tilde{t} - s) - 1\\
			&\ge -C(1 + \tilde{t} - s).
		\end{align*}
		Together with \eqref{cr:Bratio} \textup{(}with $\varepsilon = a_0/2$ and \eqref{cr:Lambda_v}\textup{)}, this gives
		\begin{equation*}
			\frac{B_N(x, \tilde{t}) Y_N(\tilde{t})}{B_N(x, s) Y_N(s)} \ge c e^{-C(\tilde{t} - s)}, \qquad 0 \le s < \tilde{t} \le \tilde{T}.
		\end{equation*}
		If $\tilde{t} \ge 1$, taking $s = \tilde{t} - 1$ in \eqref{cr:vrep}, dropping the nonnegative initial term, and using $\tilde{\theta} \ge \frac{1}{2}$, we find
		\begin{equation*}
			v(x, \tilde{t}) \ge \frac{c}{2}\int_{\tilde{t} - 1}^{\tilde{t}} e^{-C(\tilde{t} - \tau)}\,\mathrm{d}\tau \ge \frac{c}{2} e^{-C}.
		\end{equation*}
		For $0 \le \tilde{t} < 1$, the initial term in \eqref{cr:vrep} with $s = 0$ gives $v(x, \tilde{t}) \ge c e^{-C}\underline{v} > 0$. Setting $\underline{v}_* \triangleq \min\{c e^{-C}\underline{v},\, \frac{c}{2} e^{-C}\} > 0$ proves \eqref{cr:vbounds}, and combining \eqref{cr:vbounds} with \eqref{cr:basic} and \eqref{eq:GN} yields \eqref{cr:diss_clean}.
	\end{proof}
	
	With the uniform specific-volume bounds \eqref{cr:vbounds} in hand, we first derive the $L^2$ estimate for $v_x$.
	
	\begin{lemma}\label{cr:lem:vx}
		Under the assumptions of Theorem~\ref{thm:main}, a priori assumption \eqref{cr:boot}, and \eqref{cr:Lambda_v}, there exists a positive constant $C_7$ \textup{(}independent of $K_3, \tilde{T}$, and $\Theta$\textup{)} such that if
		\begin{equation}
			C_7 K_3^{3/2}\Lambda^{-1/4} \le 1, \label{cr:Lambda_vx}
		\end{equation}
		then
		\begin{equation}
			\sup_{0 \le \tilde{t} \le \tilde{T}} \|v_x(\tilde{t})\|_2^2 + \int_0^{\tilde{T}} \|v_x(\tilde{t})\|_2^2\,\mathrm{d}\tilde{t} \le C. \label{cr:vx_bound}
		\end{equation}
	\end{lemma}
	
	\begin{proof}
		Set $q \triangleq (\log v)_x = v_x / v$. Differentiating $\widetilde{F} = (\log v)_{\tilde{t}} - \tilde{\theta}/v + r$ in $x$ and using $\tilde{u}_{\tilde{t}} = \widetilde{F}_x$ gives
		\begin{equation*}
			q_{\tilde{t}} - \tilde{u}_{\tilde{t}} + \frac{\tilde{\theta}}{v} q = \frac{\tilde{\theta}_x}{v} - r_x.
		\end{equation*}
		Multiplying by $q$, using the identity $-\tilde{u}_{\tilde{t}} q = -(\tilde{u} q)_{\tilde{t}} + \left(\frac{\tilde{u}\tilde{u}_x}{v}\right)_x - \frac{\tilde{u}_x^2}{v}$, integrating over $\mathbb{R}$, and applying Young's inequality yields
		\begin{equation}
			\frac{\mathrm{d}}{\mathrm{d}\tilde{t}}\int_{\mathbb{R}} \left(\frac{1}{2}q^2 - \tilde{u} q\right)\mathrm{d}x + \frac{1}{2}\int_{\mathbb{R}} \frac{\tilde{\theta}}{v} q^2\,\mathrm{d}x \le \int_{\mathbb{R}} \frac{\tilde{u}_x^2}{v}\,\mathrm{d}x + \frac{1}{2}\int_{\mathbb{R}} \frac{\tilde{\theta}_x^2}{v\tilde{\theta}}\,\mathrm{d}x + \left|\int_{\mathbb{R}} r_x q\,\mathrm{d}x\right|. \label{cr:q_ineq}
		\end{equation}
		Expanding $$r_x = \frac{\tilde{\theta}^{-1/2}\tilde{\theta}_x\tilde{u}_x}{2 v} + \frac{(\tilde{\theta}^{1/2} - 1)\tilde{u}_{xx}}{v} - \frac{(\tilde{\theta}^{1/2} - 1)\tilde{u}_x q}{v}$$ and using \eqref{cr:boot}, \eqref{cr:oscM},  \eqref{cr:vbounds},  \eqref{cr:diss_clean},	and \eqref{cr:Lambda_vx}, we have
		\begin{align*}
			&\int_0^{\tilde{T}} \left|\int_{\mathbb{R}} r_x q\,\mathrm{d}x\right|\mathrm{d}\tilde{t} \\
			&\quad \le C\left(\int_0^{\tilde{T}} \|\tilde{\theta}_x\|_2^2\,\mathrm{d}\tilde{t}\right)^{1/2}\left(\sup_{\tilde{t}}\|q\|_2^2\int_0^{\tilde{T}} \|\tilde{u}_x\|_\infty^2\,\mathrm{d}\tilde{t}\right)^{1/2}\\
			&\qquad + C\left(\int_0^{\tilde{T}} \|\tilde{\theta} - 1\|_\infty^4\,\mathrm{d}\tilde{t}\right)^{1/4}\left(\int_0^{\tilde{T}} \|\tilde{u}_{xx}\|_2^2\,\mathrm{d}\tilde{t}\right)^{1/2}\left(\sup_{\tilde{t}}\|q\|_2^2\int_0^{\tilde{T}} \|q\|_2^2\,\mathrm{d}\tilde{t}\right)^{1/4}\\
			&\qquad + C\left(\int_0^{\tilde{T}} \|\tilde{\theta} - 1\|_\infty^4\,\mathrm{d}\tilde{t}\right)^{1/4}\left(\int_0^{\tilde{T}} \|\tilde{u}_x\|_\infty^2\,\mathrm{d}\tilde{t}\right)^{1/2}\left(\sup_{\tilde{t}}\|q\|_2^6\int_0^{\tilde{T}} \|q\|_2^2\,\mathrm{d}\tilde{t}\right)^{1/4}\\
			&\quad \le C_7 K_3^{3/2}\Lambda^{-1/4} \le 1.
		\end{align*}
		Since $\int_{\mathbb{R}}(\frac{1}{2}q^2 - \tilde{u}q)\,\mathrm{d}x \ge \frac{1}{4}\|q\|_2^2 - C$ and $\frac{\tilde{\theta}}{2 v} \ge c > 0$, integrating \eqref{cr:q_ineq} and using \eqref{cr:diss_clean} proves \eqref{cr:vx_bound}.
	\end{proof}
	
	Next, we establish the $H^1$ estimate for $\tilde{u}_x$.
	
	\begin{lemma}\label{cr:lem:ux}
		Under the assumptions of Theorem~\ref{thm:main}, a priori assumption \eqref{cr:boot}, \eqref{cr:Lambda_v}, and \eqref{cr:Lambda_vx}, there exists a positive constant $C_8$ \textup{(}independent of $K_3, \tilde{T}$, and $\Theta$\textup{)} such that if
		\begin{equation}
			C_8 K_3^2\Lambda^{-1} \le 1, \label{cr:Lambda_ux}
		\end{equation}
		then
		\begin{equation}
			\sup_{0 \le \tilde{t} \le \tilde{T}} \|\tilde{u}_x(\tilde{t})\|_2^2 + \int_0^{\tilde{T}} \left(\|\tilde{u}_{xx}\|_2^2 + \|\tilde{u}_x\|_\infty^2 + \|\tilde{u}_x\|_\infty^4\right)\mathrm{d}\tilde{t} \le C. \label{cr:ux_bound}
		\end{equation}
	\end{lemma}
	
	\begin{proof}
		Multiplying the expanded momentum equation in \eqref{cr:system} by $-\tilde{u}_{xx}$ and integrating over $\mathbb{R}$ gives
		\begin{equation*}
			\frac{1}{2}\frac{\mathrm{d}}{\mathrm{d}\tilde{t}}\|\tilde{u}_x\|_2^2 + \int_{\mathbb{R}} \frac{\tilde{\theta}^{1/2}}{v}\tilde{u}_{xx}^2\,\mathrm{d}x = \int_{\mathbb{R}} \left(\frac{\tilde{\theta}^{1/2}\tilde{u}_x v_x}{v^2} + \frac{\tilde{\theta}_x}{v} - \frac{\tilde{\theta} v_x}{v^2} - \frac{\tilde{\theta}^{-1/2}\tilde{\theta}_x\tilde{u}_x}{2 v}\right)\tilde{u}_{xx}\,\mathrm{d}x.
		\end{equation*}
		Using \eqref{cr:boot}, \eqref{cr:vbounds}, \eqref{cr:vx_bound}, $\|\tilde{u}_x\|_\infty^2 \le 2\|\tilde{u}_x\|_2\|\tilde{u}_{xx}\|_2$, and Young's inequality, we get
		\begin{equation*}
			\frac{\mathrm{d}}{\mathrm{d}\tilde{t}}\|\tilde{u}_x\|_2^2 + c\|\tilde{u}_{xx}\|_2^2 \le C\left(\|\tilde{u}_x\|_2^2 + \|v_x\|_2^2 + \|\tilde{\theta}_x\|_2^2 + \|\tilde{\theta}_x\|_2^4\|\tilde{u}_x\|_2^2\right).
		\end{equation*}
		By virtue of \eqref{cr:boot}, \eqref{cr:diss_clean}, and \eqref{cr:Lambda_ux}, we obtain
		\begin{equation*}
			\int_0^{\tilde{T}} \|\tilde{\theta}_x\|_2^4\|\tilde{u}_x\|_2^2\,\mathrm{d}\tilde{t} \le \sup_{\tilde{t}\in[0,\tilde T]}\|\tilde{\theta}_x\|_2^2 \sup_{\tilde{t}\in[0,\tilde T]}\|\tilde{u}_x\|_2^2 \int_0^{\tilde{T}} \|\tilde{\theta}_x\|_2^2\,\mathrm{d}\tilde{t} \le C_8 K_3^2\Lambda^{-1} \le 1.
		\end{equation*}
		Integrating the differential inequality in time and using \eqref{cr:diss_clean}, \eqref{cr:vx_bound}, and \eqref{eq:GN} proves \eqref{cr:ux_bound}.
	\end{proof}
	
	We now derive the weighted temperature-gradient estimate and the uniform $L^\infty$ contraction for $\tilde{\theta}$.
	
	\begin{lemma}\label{cr:lem:temp}
		Under the assumptions of Lemma~\ref{cr:lem:ux}, set
		\begin{equation}
			\gamma_* \triangleq \min\left\{\beta - \frac{1}{2},\, 2\right\} > 0, \qquad \tilde{\tau} \triangleq \min\left\{1,\, \Theta^{5/2 - \beta}\right\}, \qquad \tilde{\sigma}(\tilde{t}) \triangleq \min\{1,\, \tilde{t} + \tilde{\tau}\}. \label{cr:gammastar}
		\end{equation}
		Then it holds that
		\begin{equation}
			\int_0^{\tilde{T}} \tilde{\sigma}(\tilde{t})\|\tilde{\theta}_{\tilde{t}}(\tilde{t})\|_2^2\,\mathrm{d}\tilde{t} \le C, \qquad \sup_{0 \le \tilde{t} \le \tilde{T}}\|\tilde{\theta}_x(\tilde{t})\|_2^2 \le C\Theta^{-\gamma_*}, \qquad \sup_{0 \le \tilde{t} \le \tilde{T}}\|\tilde{\theta}(\tilde{t}) - 1\|_\infty \le C\Theta^{-\gamma_*/4}. \label{cr:temp_tight}
		\end{equation}
	\end{lemma}
	
	\begin{proof}
		Define $Y_\beta(\tilde{t}) \triangleq \Lambda\int_{\mathbb{R}} \frac{\tilde{\theta}^{2\beta}\tilde{\theta}_x^2}{v}\,\mathrm{d}x$. By \eqref{cr:boot} and \eqref{cr:diss_clean}, $\int_0^{\tilde{T}} Y_\beta(\tilde{t})\,\mathrm{d}\tilde{t} \le C$. Multiplying the temperature equation in \eqref{cr:system} by $\tilde{\theta}^\beta\tilde{\theta}_{\tilde{t}}$, integrating by parts over $\mathbb{R}$, and using $(\tilde{\theta}^\beta\tilde{\theta}_{\tilde{t}})_x = (\tilde{\theta}^\beta\tilde{\theta}_x)_{\tilde{t}}$ and $v_{\tilde{t}} = \tilde{u}_x$, we obtain the exact identity
		\begin{equation*}
			\frac{1}{2} Y_\beta'(\tilde{t}) + \int_{\mathbb{R}} \tilde{\theta}^\beta\tilde{\theta}_{\tilde{t}}^2\,\mathrm{d}x = \int_{\mathbb{R}} \left(\frac{\tilde{\theta}^{\beta + 1/2}}{v}\tilde{u}_x^2 - \frac{\tilde{\theta}^{\beta + 1}}{v}\tilde{u}_x\right)\tilde{\theta}_{\tilde{t}}\,\mathrm{d}x - \frac{\Lambda}{2}\int_{\mathbb{R}} \frac{\tilde{\theta}^{2\beta}}{v^2}\tilde{u}_x\tilde{\theta}_x^2\,\mathrm{d}x.
		\end{equation*}
		Using \eqref{cr:boot}, \eqref{cr:vbounds}, Young's inequality on the first integral, and $\|\tilde{u}_x\|_\infty \le 1 + \|\tilde{u}_x\|_\infty^2$ on the last integral yields
		\begin{equation*}
			\frac{1}{2} Y_\beta'(\tilde{t}) + \frac{1}{2}\int_{\mathbb{R}} \tilde{\theta}^\beta\tilde{\theta}_{\tilde{t}}^2\,\mathrm{d}x \le C\bigl(1 + \|\tilde{u}_x\|_\infty^2\bigr) Y_\beta(\tilde{t}) + C\|\tilde{u}_x\|_2^2 + C\|\tilde{u}_x\|_\infty^2\|\tilde{u}_x\|_2^2.
		\end{equation*}
		Multiplying by $2\tilde{\sigma}(\tilde{t})$, noticing $\tilde{\sigma} Y_\beta \le  Y_\beta$, and using \eqref{cr:ux_bound} yields
		\begin{equation*}
			\frac{\mathrm{d}}{\mathrm{d}\tilde{t}}\left(\tilde{\sigma} Y_\beta\right) + \tilde{\sigma}\int_{\mathbb{R}} \tilde{\theta}^\beta\tilde{\theta}_{\tilde{t}}^2\,\mathrm{d}x \le C\|\tilde{u}_x\|_\infty^2(\tilde{\sigma} Y_\beta) + C Y_\beta + C\left(\|\tilde{u}_x\|_2^2 + \|\tilde{u}_x\|_\infty^4\right).
		\end{equation*}
		At $\tilde{t} = 0$, \eqref{cr:initbounds}, \eqref{cr:initH1} give $\tilde{\sigma}(0) Y_\beta(0) \le C\tilde{\tau}\Lambda\Theta^{-2} = C\tilde{\tau}\Theta^{\beta - 5/2} \le C$. Applying Gronwall's inequality together with \eqref{cr:diss_clean} and \eqref{cr:ux_bound} gives
		\begin{equation*}
			\sup_{0 \le \tilde{t} \le \tilde{T}}\left(\tilde{\sigma}(\tilde{t}) Y_\beta(\tilde{t})\right) + \int_0^{\tilde{T}} \tilde{\sigma}(\tilde{t})\int_{\mathbb{R}} \tilde{\theta}^\beta\tilde{\theta}_{\tilde{t}}^2\,\mathrm{d}x\,\mathrm{d}\tilde{t} \le C.
		\end{equation*}
		Since $\tilde{\sigma}(\tilde{t})\Lambda \ge \tilde{\tau}\Lambda = \Theta^{\gamma_*}$ and $\frac{1}{2} \le \tilde{\theta} \le 2$, this yields the first two bounds in \eqref{cr:temp_tight}, while \eqref{eq:GN} and \eqref{cr:basic} give the third.
	\end{proof}
	
	Combining Lemmas~\ref{cr:lem:vbounds}--\ref{cr:lem:temp}, we summarize the complete uniform-in-time a priori estimate for the case $\alpha = \frac{1}{2}$.
	
	\begin{proposition}\label{cr:prop:closure}
		Under the assumptions of Theorem~\ref{thm:main}, let $\underline{v}_*, \overline{v}_*, C_6, C_7, C_8$, and $\gamma_*$ be as in Lemmas~\ref{cr:lem:vbounds}--\ref{cr:lem:temp}. There exists a constant $C_9 \ge 2$ independent of $K_3, T$, and $\Theta$, such that, choosing
		\begin{align*}
			K_3 &\triangleq 4\max\left\{\underline{v}_*^{-1},\, \overline{v}_*,\, C_9,\, \underline{v}^{-1},\, \overline{v},\, 2 K_0^2\right\},\\
			\Theta_5 &\triangleq \max\left\{2,\; 8 C_S K_0,\; \left(C_6^3 K_3^7\right)^{\frac{1}{\beta - 1/2}},\; \left(C_7^4 K_3^6\right)^{\frac{1}{\beta - 1/2}},\; \left(C_8 K_3^2\right)^{\frac{1}{\beta - 1/2}},\; (4 C_9)^{\frac{4}{\gamma_*}}\right\},
		\end{align*}
		if $\Theta \ge \Theta_5$ and \eqref{cr:boot} holds on $\mathbb{R} \times [0, \tilde{T}]$, then
		\begin{equation}
			\frac{4}{K_3} \le v(x, \tilde{t}) \le \frac{K_3}{4}, \qquad \frac{3}{4} \le \tilde{\theta}(x, \tilde{t}) \le \frac{5}{4}, \qquad \mathcal{N}_{\tilde{T}} \le \frac{K_3}{4}, \label{cr:contracted}
		\end{equation}
		in particular,
		\begin{equation}
			\underline{v}_* \le v(x, t) \le \overline{v}_*, \qquad \frac{3}{4}\Theta \le \theta(x, t) \le \frac{5}{4}\Theta, \qquad (x, t) \in \mathbb{R} \times [0, T], \label{cr:orig_states}
		\end{equation}
		and, for a positive constant $\mathcal{M}(\Theta)$ independent of $T$,
		\begin{equation}
			\sup_{0 \le t \le T} \|(v - 1, u, \theta - \Theta)(t)\|_{H^1}^2 + \int_0^T \left(\|v_x\|_2^2 + \|(u_x, \theta_x)\|_{H^1}^2 + \|(u_t, \theta_t)\|_2^2\right)\mathrm{d}t \le \mathcal{M}(\Theta). \label{cr:orig_H1}
		\end{equation}
	\end{proposition}
	
	\begin{proof}
		Combining \eqref{cr:entropy}, \eqref{cr:basic}, and Lemmas~\ref{cr:lem:vbounds}--\ref{cr:lem:temp}, we obtain a constant $C_9 \ge 2$, independent of $K_3, \tilde{T}$, and $\Theta$, such that whenever \eqref{cr:boot}, \eqref{cr:Lambda_v}, \eqref{cr:Lambda_vx}, and \eqref{cr:Lambda_ux} hold on $[0, \tilde{T}]$,
		\begin{equation*}
			\underline{v}_* \le v \le \overline{v}_*, \qquad \mathcal{N}_{\tilde{T}} \le C_9, \qquad \sup_{0 \le \tilde{t} \le \tilde{T}}\|\tilde{\theta}(\tilde{t}) - 1\|_\infty \le C_9\Theta^{-\gamma_*/4}.
		\end{equation*}
		With $K_3$ and $\Theta_5$ chosen as above, every $\Theta \ge \Theta_5$ satisfies $\Lambda = \Theta^{\beta - 1/2} \ge 1$, \eqref{cr:Lambda_v}, \eqref{cr:Lambda_vx}, \eqref{cr:Lambda_ux}, and $C_9\Theta^{-\gamma_*/4} \le \frac{1}{4}$. Thus \eqref{cr:contracted} and \eqref{cr:orig_states} follow directly on $\mathbb{R} \times [0, \tilde{T}]$.
		
		For this fixed $\Theta \ge \Theta_5$, the momentum equation in \eqref{cr:system} together with \eqref{cr:orig_states}, \eqref{cr:vx_bound}, and \eqref{cr:ux_bound} directly yields $$\int_0^{\tilde{T}} \|\tilde{u}_{\tilde{t}}\|_2^2\,\mathrm{d}\tilde{t} \le \mathcal{M}(\Theta).$$ Since $\tilde{\sigma}(\tilde{t}) \ge \tilde{\tau} > 0$, \eqref{cr:temp_tight} gives $$\int_0^{\tilde{T}} \|\tilde{\theta}_{\tilde{t}}\|_2^2\,\mathrm{d}\tilde{t} \le \mathcal{M}(\Theta).$$ Expanding the temperature equation in \eqref{cr:system} yields
		\begin{equation*}
			\tilde{\theta}_{xx} = \frac{v}{\Lambda\tilde{\theta}^\beta}\left(\tilde{\theta}_{\tilde{t}} + \frac{\tilde{\theta}}{v}\tilde{u}_x - \frac{\tilde{\theta}^{1/2}}{v}\tilde{u}_x^2\right) - \frac{\beta}{\tilde{\theta}}\tilde{\theta}_x^2 + \frac{v_x}{v}\tilde{\theta}_x.
		\end{equation*}
		Applying $\|\tilde{\theta}_x\|_\infty^2 \le 2\|\tilde{\theta}_x\|_2\|\tilde{\theta}_{xx}\|_2$ and Young's inequality gives
		\begin{align*}
			\int_0^{\tilde{T}} \|\tilde{\theta}_{xx}\|_2^2\,\mathrm{d}\tilde{t} &\le \mathcal{M}(\Theta) + \frac{1}{2}\int_0^{\tilde{T}} \|\tilde{\theta}_{xx}\|_2^2\,\mathrm{d}\tilde{t} + \mathcal{M}(\Theta)\int_0^{\tilde{T}} \|\tilde{\theta}_x\|_2^2\left(\|\tilde{\theta}_x\|_2^4 + \|v_x\|_2^4\right)\mathrm{d}\tilde{t} \\
			&\le \frac{1}{2}\int_0^{\tilde{T}} \|\tilde{\theta}_{xx}\|_2^2\,\mathrm{d}\tilde{t} + \mathcal{M}(\Theta).
		\end{align*}
		Absorbing $\frac{1}{2}\int_0^{\tilde{T}} \|\tilde{\theta}_{xx}\|_2^2\,\mathrm{d}\tilde{t}$ and reverting to the original variables via \eqref{cr:rescale} proves \eqref{cr:orig_H1}.
	\end{proof}

\section{Proof of Theorem~\ref{thm:main}: large-time behavior}
\label{sec:continuation}

In this section, we complete the proof of
Theorem~\ref{thm:main} by establishing the large-time
behavior of the global strong solution.

First, set
\begin{equation*}
	\Theta_0 \triangleq
	\begin{cases}
		\Theta_2, & \text{if } \alpha > \frac{1}{2},\
		0 \le \beta \le n + 1,\ \alpha + \beta > 1,\\[2pt]
		\Theta_4, & \text{if } \alpha > \frac{1}{2},\
		\beta > n + 1,\\[2pt]
		\Theta_5, & \text{if } \alpha = \frac{1}{2},\
		\beta > \frac{1}{2},
	\end{cases}
\end{equation*}
where $\Theta_2$, $\Theta_4$ and $\Theta_5$ are the constants
given in Propositions~\ref{mc:prop:main},
\ref{hc:prop:closure} and~\ref{cr:prop:closure}, respectively.
For any fixed $\Theta \ge \Theta_0$, combining the
uniform-in-time a priori estimates established in these
propositions with the local existence and uniqueness of
strong solutions
\textup{(}cf.~\cite{Kazhikhov1982,LiLiang2016,LiXu2026}\textup{)},
we conclude by a standard continuation argument that
the Cauchy problem \eqref{eq:v}--\eqref{eq:farfield}
admits a unique global strong solution $(v,u,\theta)$
satisfying \eqref{eq:strongclass} for every $T>0$,
as well as \eqref{eq:globalstates} and
\eqref{eq:globalenergy}.

It remains to establish the large-time behavior
\eqref{eq:decay}, which is established in the following proposition.

\begin{proposition}[Large-time behavior]\label{prop:decay}
	Under the assumptions of Theorem~\ref{thm:main},
	the global strong solution $(v,u,\theta)$ satisfies,
	as $t\to\infty$,
	\begin{equation}
		\|(v_x,u_x,\theta_x)(t)\|_2
		\longrightarrow 0.
		\label{dec:grad_zero}
	\end{equation}
	Moreover, for every $2<p\le\infty$,
	\begin{equation}
		\|(v-1,u,\theta-\Theta)(t)\|_p
		\longrightarrow 0.
		\label{dec:Lp_zero}
	\end{equation}
\end{proposition}

\begin{proof}
	By \eqref{eq:globalenergy}, we have
	\begin{equation*}
		\int_0^\infty
		\|(v_x,u_x,\theta_x)(t)\|_2^2\,\mathrm{d}t
		\le \mathcal{M}(\Theta)<\infty.
	\end{equation*}
	
	First, it follows from \eqref{eq:v} that
	\begin{equation*}
		\frac{\mathrm{d}}{\mathrm{d}t}
		\int_{\mathbb{R}}v_x^2\,\mathrm{d}x
		=2\int_{\mathbb{R}}v_xu_{xx}\,\mathrm{d}x.
	\end{equation*}
	Thus, by the Cauchy--Schwarz inequality and
	\eqref{eq:globalenergy}, we obtain
	\begin{equation}
		\int_0^\infty
		\left|\frac{\mathrm{d}}{\mathrm{d}t}
		\|v_x(t)\|_2^2\right|\mathrm{d}t
		\le \int_0^\infty
		\left(\|v_x\|_2^2+\|u_{xx}\|_2^2\right)
		\mathrm{d}t
		\le \mathcal{M}(\Theta)<\infty.
		\label{dec:vx_W11}
	\end{equation}
	
	Similarly, integrating by parts and using
	\eqref{eq:globalenergy}, we have
	\begin{equation}
		\begin{aligned}
			&\int_0^\infty\left(
			\left|\frac{\mathrm{d}}{\mathrm{d}t}
			\|u_x(t)\|_2^2\right|
			+\left|\frac{\mathrm{d}}{\mathrm{d}t}
			\|\theta_x(t)\|_2^2\right|
			\right)\mathrm{d}t\\
			&\quad\le 2\int_0^\infty\int_{\mathbb{R}}
			\left(|u_{xx}u_t|+|\theta_{xx}\theta_t|\right)
			\mathrm{d}x\,\mathrm{d}t\\
			&\quad\le \int_0^\infty
			\left(\|u_{xx}\|_2^2+\|u_t\|_2^2
			+\|\theta_{xx}\|_2^2+\|\theta_t\|_2^2\right)
			\mathrm{d}t
			\le \mathcal{M}(\Theta)<\infty.
		\end{aligned}
		\label{dec:utheta_W11}
	\end{equation}
	Consequently, it follows from \eqref{eq:globalenergy},
	\eqref{dec:vx_W11} and \eqref{dec:utheta_W11} that
	\begin{equation*}
		\|v_x(t)\|_2^2,\quad
		\|u_x(t)\|_2^2,\quad
		\|\theta_x(t)\|_2^2
		\in W^{1,1}(0,\infty).
	\end{equation*}
	Thus, each of these quantities has a finite limit
	as $t\to\infty$, which must be zero by its
	integrability over $(0,\infty)$.
	This proves \eqref{dec:grad_zero}.
	
	Finally, applying the Gagliardo--Nirenberg inequality
	\eqref{eq:GN} together with \eqref{eq:globalenergy}
	and \eqref{dec:grad_zero}, we obtain, for every
	$2<p\le\infty$,
	\begin{equation*}
		\begin{aligned}
			\|(v-1,u,\theta-\Theta)(t)\|_p
			\le C_p
			\|(v-1,u,\theta-\Theta)(t)\|_2^{
				\frac{1}{2}+\frac{1}{p}}
			\|(v_x,u_x,\theta_x)(t)\|_2^{
				\frac{1}{2}-\frac{1}{p}},
		\end{aligned}
	\end{equation*}
	which proves \eqref{dec:Lp_zero}.
\end{proof}

Combining \eqref{dec:grad_zero} and \eqref{dec:Lp_zero}
yields \eqref{eq:decay}, which completes the proof of
Theorem~\ref{thm:main}.

	\medskip
	\noindent\textbf{Declaration of generative AI use:}
	During the preparation of this manuscript, the authors used generative AI tools to assist with English-language editing, checking mathematical arguments, and organizing relevant literature. The authors take full responsibility for the accuracy and integrity of the manuscript, including the mathematical results and references.
	
	\medskip
	\noindent\textbf{Data availability statement:}
	No datasets were generated or analyzed during the current study.
	
	{\footnotesize 
		
	} 
\end{document}